\documentclass[aos,preprint]{imsart}

\RequirePackage{amsthm,amsmath,amsfonts,amssymb}
\RequirePackage[authoryear]{natbib}
\providecommand{\bseriesno}[1]{\textbf{#1}} 
\RequirePackage[colorlinks,citecolor=blue,urlcolor=blue]{hyperref}
\RequirePackage{graphicx}

\startlocaldefs

\numberwithin{equation}{section}
\theoremstyle{plain}
\newtheorem{theorem}{Theorem}[section]
\newtheorem{proposition}[theorem]{Proposition}
\newtheorem{lemma}[theorem]{Lemma}
\newtheorem{corollary}[theorem]{Corollary}
\theoremstyle{definition}

\newtheorem{remark}[theorem]{Remark}

\usepackage[linesnumbered,ruled,noend,nosemicolon]{algorithm2e} 
\usepackage{etoolbox}
\makeatletter
\patchcmd{\@algocf@start}{-1.5em}{0pt}{}{}
\makeatother

\usepackage{enumerate}
\usepackage{physics}
\usepackage{dsfont} 
\usepackage{upgreek} 

\newcommand{\nft}[1]{\normalfont\text{#1}}			

\newcommand{\nat}{\mathbb{N}}						
\newcommand{\R}{\mathbb{R}}							
\newcommand{\sph}{\mathbb{S}}						
\newcommand{\sphsurf}{\mathfrak{s}}					
\renewcommand{\S}{\mathcal{S}}						
\newcommand{\fatzero}{\mathbf{0}}					
\newcommand{\esssup}{\nft{ess\,sup\,}}				

\newcommand{\F}{\mathcal{F}}						
\newcommand{\B}{\mathcal{B}}						
\renewcommand{\d}{\mathrm{d}} 						
\newcommand{\ind}{\mathds{1}}						
\newcommand{\U}{\mathcal{U}} 						
\newcommand{\nor}{\mathcal{N}}						

\newcommand{\W}{\mathcal{W}}						
\newcommand{\Dob}{\nft{Dob}}						

\newcommand{\gap}{\nft{gap}}						
\newcommand{\Dir}{\mathcal{E}}						

\newcommand{\I}{I}									
\newcommand{\rmode}{r_{\ast}}						
\newcommand{\Lsph}{L_{\nft{sph}}}					
\newcommand{\Lray}{L_{\nft{ray}}}					
\newcommand{\UD}{D_t}								
\newcommand{\UR}{R_t}								
\newcommand{\URproj}{\mathrm{R}_t}					

\newcommand{\nchains}{n_{\nft{chains}}}				
\newcommand{\nits}{n_{\nft{its}}}					
\newcommand{\nburn}{n_{\nft{burn}}}					
\newcommand{\nibp}{n_{\nft{ibp}}}					
\newcommand{\natt}{n_{\nft{att}}}					
\newcommand{\nwarmup}{n_{\nft{warm-up}}}			
\newcommand{\nhom}{n_{\nft{hom}}}					
\newcommand{\wibp}{\mathsf{w}_{\nft{ibp}}}			
\newcommand{\watt}{\mathsf{w}_{\nft{att}}}			

\newcommand{\ccint}[2]{[#1,#2]}						
\newcommand{\ooint}[2]{(#1,#2)}						
\newcommand{\ocint}[2]{(#1,#2]}						
\newcommand{\coint}[2]{[#1,#2)}						
\newcommand{\cointb}[2]{\big[#1,#2\big)}			

\newcommand{\ra}{\rightarrow}

\endlocaldefs

\begin{document}

\begin{frontmatter}

\title{Dimension-independent spectral gap of\\ Gibbsian polar slice sampling}
\runtitle{Dimension-independent spectral gap of GPSS}

\begin{aug}
	\author[A]{\fnms{Daniel}~\snm{Rudolf}\ead[label=e1]{daniel.rudolf@uni-passau.de}}
	\author[B]{\fnms{Philip}~\snm{Schär}\ead[label=e2]{philip.schaer@uni-potsdam.de}\orcid{0009-0004-1070-1318}}
	\address[A]{Faculty of Computer Science and Mathematics, University Passau \printead[presep={ ,\ }]{e1}}
	\address[B]{Institute of Mathematics, University of Potsdam \printead[presep={,\ }]{e2}}
\end{aug}

\begin{abstract}
	Gibbsian polar slice sampling (GPSS) is a Markov chain Monte Carlo method for approximate sampling from target distributions, whose transition mechanism alternately updates direction and radius component of the current state. For rotationally invariant target densities, we prove lower bounds on the spectral gap of GPSS that do not depend on the dimension. The bounds are $1/16$ if the density is log-concave along rays, and $(m-1)/(16m)$ if it has polynomial tails equivalent to those of a multivariate $t$-distribution with $m > 2$ degrees of freedom. In particular, for $m = 3$ the spectral gap of GPSS is at least $1/24$, regardless of the dimension. We obtain the bounds from a spectral gap comparison of GPSS with ideal polar slice sampling, in combination with a dimension-independent contraction result for a geodesic random walk on the sphere. Numerical experiments confirm that the performance of GPSS is stable with respect to the dimension. Beyond rotational invariance, we apply GPSS combined with parallel affine transformation tuning to Bayesian logistic regression. In this setting, for challenging heavy-tailed posteriors its efficiency is lower than for a light-tailed one, but among the samplers considered it still requires the fewest target density evaluations per effective sample.
\end{abstract}



\end{frontmatter}

\section{Introduction} \label{Sec:intro}

In Bayesian inference, generative modeling, and computational statistics, drawing samples from a target distribution is a recurring fundamental problem that can be tackled by Markov chain Monte Carlo (MCMC) based algorithms. The performance of classical approaches, such as random walk Metropolis (RWM), the Metropolis-adjusted Langevin algorithm (MALA), or Hamiltonian Monte Carlo (HMC), usually depends on the state space dimension, see e.g.~\cite{RGG97_scaling,RoRo98_MALA_scaling,Beskos_HMC_tuning,Andrieu_Metropolis_conv}, and on tail-properties of the target, see e.g.~\cite{MALA_geom_ergod_conds,JarnerTweedie_necessary,JarnerRoberts_heavy,Livingstone_HMC_ergodicity}. Heavy-tailed targets arise particularly in statistical applications, for instance as posteriors in logistic regression for separable data under the Cauchy and Student-$t$ priors recommended by \cite{Gelman_weakly_informative}.

In this context, our investigation is driven by the empirical performance of the recently introduced \textit{Gibbsian polar slice sampling} (GPSS) approach of \cite{GPSS}, which in numerical experiments appears to perform independently of the dimension and robustly with respect to moderate polynomial tails, at least when the target is in isotropic position. Our goal is to explain this behavior theoretically and to examine numerically to what extent it persists beyond the setting of our theory.

For this we consider the sampling problem of a generic target distribution, say $\nu$, within a Euclidean setting. For $d \in \nat$ with $d \geq 2$ let $G\subseteq \R^d$ and $p \colon G \to \ooint{0}{\infty}$ be an unnormalized Lebesgue density such that the distribution $\nu$ on the measurable space $(G,\B(G))$ takes the form
\begin{equation}
	\nu(A)
	= \frac{\int_A p(x) \d x}{\int_G p(x) \d x} ,
	\qquad A \in \B(G) .
	\label{Eq:sampling_problem_Euc}
\end{equation}
We assume that $p$ can be evaluated pointwise and that $\int_G p(x)\, \d x \in \ooint{0}{\infty}$, where the denominator in \eqref{Eq:sampling_problem_Euc} is in general not explicitly known. This framework covers Bayesian inference, where $\nu$ is the posterior distribution and $p$ the product of prior density and likelihood, and also appears naturally in statistical physics and computer science.

We explain the GPSS approach in this context. As a form of preprocessing, GPSS transforms the target Lebesgue density $p$ into $\varrho := Z(p)$, where 
\begin{equation}
Z(p) \colon
	\mathbb{R}^d
	\ra \coint{0}{\infty} , \quad
	x \mapsto \ind_G(x) \, \norm{x}^{d-1} p(x) ,
	\label{Eq:PSS_density_trf}
\end{equation}
with $\norm{x}=\sqrt{\langle x, x \rangle}$ being the Euclidean norm and $\langle x, y \rangle$, for $x,y\in\R^d$, being the corresponding inner product. Then $\varrho$ is an (unnormalized) density of $\nu$ relative to the \textit{polar coordinates measure} $\zeta$, defined by
\begin{equation}
	\zeta(A)
	:= \int_A \norm{x}^{1-d} \d x ,
	\qquad A \in \B(G) .
	\label{Eq:PSS_ref_measure}
\end{equation}
The algorithmic form of the transition mechanism of GPSS\footnote{In the algorithm and elsewhere, by $\U_S$ we denote the uniform distribution on an arbitrary set $S$ whenever it is well-defined.}, cf. Algorithm~\ref{Alg:GPSS}, corresponds to a transition kernel on $(G,\B(G))$. This allows the simulation of a corresponding finite length trajectory of a Markov chain\footnote{Let $(\Omega,\mathcal{A},\mathbb{P})$ be a generic probability space on which all appearing random variables are defined.} $(X_n)_{n \in \nat_0}$, with the aim that the distribution of $X_N$ is `close' to $\nu$ for sufficiently large $N \in \nat$. 

\begin{figure}[t]
	\centering \normalsize
	\begin{minipage}{0.75\textwidth}
		\begin{algorithm}[H]
			\caption{GPSS transition mechanism}
			\label{Alg:GPSS}
			\KwIn{transformed density $\varrho = Z(p) \colon \mathbb{R}^d \ra \coint{0}{\infty}$, current state $\fatzero \neq x \in G$, initial interval length parameter $\mathsf{w} > 0$}
			\KwOut{next instance/state $y\in G$}
			Set $r := \norm{x}$ and $\theta := x / r$. \;
			Draw $T \sim \U_{\ooint{0}{\varrho(x)}}$, call the result $t$. \;
			Set $\widetilde{\theta} := \texttt{DirUp}(\varrho, t, r, \theta)$ (see Algorithm~\ref{Alg:dir_up}). \;
			Set $\widetilde{r} := \texttt{RadUp}(\varrho, t, r, \widetilde{\theta}, \mathsf{w})$ (see Algorithm~\ref{Alg:rad_up}). \;
			\Return{$y := \widetilde{r} \widetilde{\theta}$}
		\end{algorithm}
	\end{minipage}
\end{figure}

As visible in Algorithm~\ref{Alg:GPSS}, GPSS exploits the fact that any non-zero $x\in G$ can be represented in polar coordinates, i.e., as product $x = r \theta $, of a radius variable $r > 0$ and a direction vector $\theta \in \sph^{d-1}$, where
\begin{equation*}
	\sph^{d-1}
	:= \{\theta \in \R^d \colon \norm{\theta} = 1\}
\end{equation*}
denotes the $(d-1)$-dimensional Euclidean unit sphere. With that a transition of GPSS from $x = r \theta$ consists of three major steps: Firstly, an auxiliary variable $t$ is drawn from the uniform distribution on $\ooint{0}{\varrho(x)}$, denoted as $\U_{\ooint{0}{\varrho(x)}}$. Secondly, $t$ is used to perform a \textit{direction update}, which employs \textit{geodesic slice sampling on the sphere}, proposed by \cite{GSSS}. With that the direction component $\theta$ of the current state is updated to a new value $\widetilde{\theta} \in \sph^{d-1}$, while leaving the current radius component $r$ unchanged. Thirdly, a radius update takes place that returns $\widetilde{r}>0$. It relies on the \textit{stepping-out and shrinkage procedures} of \cite{Neal_HUSS} and depends on both, $t$ and the new direction $\widetilde{\theta}$. Then the next state $y := \widetilde{r} \widetilde{\theta}$ is returned. We now describe the direction and radius updates in more detail. 

\begin{figure}[t]
	\normalsize
	\begin{minipage}{0.485\textwidth}
		\begin{algorithm}[H]
			\caption{Direction~update $\texttt{DirUp}$}
			\label{Alg:dir_up}
			\KwIn{transformed density $\varrho$, threshold $t$, current radius $r$ and direction $\theta$}
			\KwOut{new direction $\widetilde{\theta}$}
			Draw $\mathcal{T} \sim \U_{\sph^{d-2}_{\theta}}$, call result $\tau$. \;
			Draw $W_{\max} \sim \U_{\coint{0}{2 \uppi}}$, call result $\omega_{\max}$.\;
			Set $\omega_{\min} := \omega_{\max} - 2 \uppi$. \;
			\Repeat{$\varrho(r\widetilde{\theta})>t$}{
				Draw $\widetilde{W} \sim \U_{\ccint{\omega_{\min}}{\omega_{\max}}}$, call result $\widetilde{\omega}$. \;
				Set $\widetilde{\theta} := \cos(\widetilde{\omega}) \theta + \sin(\widetilde{\omega}) \tau$. \;
				\lIf{$\widetilde{\omega} < 0$}{$\omega_{\min} := \widetilde{\omega}$}
				\lElse{$\omega_{\max} :=\widetilde{\omega}$.} 
			}
			\Return $\widetilde{\theta}$
		\end{algorithm}
	\end{minipage}
	\hfill
	\begin{minipage}{0.485\textwidth}
		\begin{algorithm}[H]
			\caption{Radius~update $\texttt{RadUp}$}
			\label{Alg:rad_up}
			\KwIn{transformed density $\varrho$, threshold $t$, current radius $r$, new direction $\widetilde{\theta}$, initial interval length $\mathsf{w} > 0$}
			\KwOut{new radius $\widetilde{r}$}
			Draw $B \sim \U_{\ccint{0}{\mathsf{w}}}$, call result $b$. \;
			Set $r_{\min} := r - b$. \;
			Set $r_{\max} := r + \mathsf{w} - b$. \;
			\While{$r_{\min} > 0$ \nft{\textbf{and}} $\varrho(r_{\min}\widetilde{\theta}) > t$}{ 
				$r_{\min} := r_{\min} - \mathsf{w}$. \;
			}
			\While{$\varrho(r_{\max}\widetilde{\theta}) > t$}{
				$r_{\max} := r_{\max} + \mathsf{w}$. \;
			}
			\Repeat{$\widetilde{r} > 0$ \nft{\textbf{and}} $\varrho(\widetilde{r}\widetilde{\theta}) > t$}{
				Draw $\widetilde{R} \sim \U_{\ccint{r_{\min}}{r_{\max}}}$, call result $\widetilde{r}$. \;
				\lIf{$\widetilde{r} < r$}{$r_{\min} := \widetilde{r}$}
				\lElse{$r_{\max} := \widetilde{r}$}
			}
			\Return $\widetilde{r}$
		\end{algorithm}
	\end{minipage}
\end{figure}

To describe the GPSS direction update, presented in Algorithm~\ref{Alg:dir_up}, we require some background on the geometry of $\sph^{d-1}$ as a Riemannian manifold. For any $\theta \in \sph^{d-1}$, the geodesics running through $\theta$ are described by the functions
\begin{equation*}
	\gamma_{\theta,\tau} \colon \R \ra \sph^{d-1},\quad 
	\omega \mapsto \cos(\omega) \theta + \sin(\omega) \tau ,
\end{equation*}
where $\tau$ is an element of the \textit{great subsphere w.r.t.~$\theta$}, which is the subset
\begin{equation*}
	\sph^{d-2}_{\theta}
	:= \{\tau \in \sph^{d-1} \colon \langle \theta, \tau \rangle = 0\}
\end{equation*}
of sphere elements orthogonal to $\theta$. Given the current state $x=r\theta$ and auxiliary variable $t$, within the direction update a geodesic $\gamma_{\theta,\tau}$, through the direction $\theta$, is chosen uniformly at random among all such geodesics by drawing the parameter $\tau \in \sph^{d-2}_{\theta}$ from the uniform distribution over $\sph^{d-2}_{\theta}$, denoted by $\U_{\sph^{d-2}_{\theta}}$, for details see \cite[Appendix~A]{GSSS}. For suitably chosen $\widetilde{\omega}\in\R$, ideally realized by the uniform distribution on $\{\omega\in\coint{0}{2\uppi}\colon \varrho(r\,\gamma_{\theta,\tau}(\omega))>t\}$, the new direction $\widetilde{\theta}$ is then set as 
\begin{equation*}
	\widetilde{\theta}
	:= \gamma_{\theta,\tau}(\widetilde{\omega})
	= \cos(\widetilde{\omega}) \theta + \sin(\widetilde{\omega}) \tau.
\end{equation*}
As this ideal sampling from the uniform distribution is deemed too computationally costly in practice, $\widetilde{\omega}$ is instead determined by the univariate shrinkage procedure of \cite{Neal_HUSS}, which essentially performs an adaptive acceptance/rejection method until it manages to hit the set $\{\omega \in \R \colon \varrho(r\,\gamma_{\theta,\tau}(\omega))>t\}$.

The radius update called within GPSS, see Algorithm~\ref{Alg:rad_up}, is easier to describe than the direction update: It aims to draw a new radius $\widetilde{r}$ uniformly distributed on the partial ray $\{r \in \coint{0}{\infty} \colon 
\varrho(r \widetilde{\theta}) > t \}.$
As this is also deemed computationally impractical, the radius update approximates the uniform sampling by means of \cite{Neal_HUSS}'s stepping-out and shrinkage procedures. Roughly speaking, the stepping-out procedure places an initial interval around $r$ and iteratively expands it until both of its endpoints lie outside the set $ \{r \in \coint{0}{\infty} \colon 
\varrho(r \widetilde{\theta}) > t \}$. The shrinkage procedure then alternates between drawing from this interval and adaptively shrinking it around $r$ until an acceptable new radius $\widetilde{r}$ has been found. In contrast to MALA and HMC, all steps of Algorithms~\ref{Alg:GPSS}--\ref{Alg:rad_up} only require evaluations of $\varrho$, and thus of $p$, but no gradients.

Denote by $H\colon G\times \B(G) \to \ccint{0}{1}$ the transition kernel of GPSS, that is, $H(x,A)$ is the probability that a single iteration of Algorithm~\ref{Alg:GPSS} starting from $x \in G$ returns a state in $A \in \B(G)$. Assume for the moment that the transition kernel $H$ is reversible w.r.t.~$\nu$. This is equivalent to the self-adjointness of the linear Markov operator $\mathrm{H} \colon \mathsf{L}^2(\nu) \to \mathsf{L}^2(\nu)$ induced by $H$, given by $\mathrm{H}f(\cdot) = \int_G f(y)\, H(\cdot,\d y)$. Here $\mathsf{L}^2(\nu)$ denotes the set of all functions $f\colon G \to \mathbb{R}$ with $\norm{f}_{\nu}^2 := \int_G \abs{f}^2 \,\d\nu < \infty$ and $\mathsf{L}^2_0(\nu)$ consists of all $f\in \mathsf{L}^2(\nu)$ that satisfy $\int_G f \d \nu=0$. Then, the spectral gap of $H$ is defined by
\begin{equation*}
	\gap_{\nu}(H) := 1 - \norm{\mathrm{H}}_{\mathsf{L}^2_0(\nu) \ra \mathsf{L}^2_0(\nu)},
\end{equation*}
where $\norm{\mathrm{H}}_{\mathsf{L}^2_0(\nu) \ra \mathsf{L}^2_0(\nu)}$ denotes the corresponding operator norm. We add further details on the description and representation of this quantity in Section \ref{SubSec:spectral_gap}.
The spectral gap is a key quantity for the performance of reversible MCMC methods. For example, the larger the gap, the smaller are non-asymptotic mean error bounds of the classical MCMC time average, see \cite[Theorem~3.41]{DanielDiss} and \cite{rudolf2015error,hofstadler2025optimal}, and the smaller are bounds on the asymptotic variance, which appears in CLT statements, see \cite{kipnis1986central}. Also explicit total variation bounds of the $n$-step distribution of the corresponding Markov chain to its stationary one are decreasing as the spectral gap increases, see for example \cite[Lemma~2]{NoRu14} or the qualitative equivalence statements in \cite{RoRo97}. This is also true w.r.t.~exponential concentration inequalities, see e.g. \cite{huang2026bernstein} and the references therein.

All the former references and facts justify that it is a crucial quantity and explicit lower bounds have numerous desirable consequences. Therefore we are interested in statements about the spectral gap of GPSS, in particular in terms of its behavior w.r.t.~the state space dimension. We now formulate our main (theoretical) results. Their proofs are postponed to Section \ref{Sec:main_res} and Appendices \ref{App:proofs_tech_lems} and \ref{App:PSS_gap_ht}.
In the first theorem we consider a rotationally invariant target density that is log-concave along rays, which covers light-tailed targets.

\begin{theorem} \label{Thm:GPSS_gap_lt}
	Let $G = \R^d$ for some $d \geq 2$. Assume that the target distribution $\nu$ on $(\R^d,\B(\R^d))$ admits a Lebesgue density $p \colon \R^d \ra \ooint{0}{\infty}$ of the form
	\begin{equation*}
		p(x)
		= \exp(-\phi(\norm{x})) ,
		\qquad \fatzero \neq x \in \R^d ,
	\end{equation*}
	where $\phi \colon \ooint{0}{\infty} \ra \R$ is twice differentiable and convex. Then the transition kernel $H$ of GPSS for $p$ is reversible w.r.t.~$\nu$ and satisfies
	\begin{equation*}
		\gap_{\nu}(H)
		\geq \frac{1}{16} ,
	\end{equation*}
	regardless of how one chooses the hyperparameter $\mathsf{w} > 0$ within the radius update, cf. Algorithm~\ref{Alg:rad_up}.
\end{theorem}

We stress that this lower bound does not depend on the dimension $d$. By the aforementioned references, it implies, among other things, dimension-independent upper bounds on the asymptotic variance and the mean error. For example, $\phi(r)=c\,r^s$ with $c>0$ and $s\geq 1$ satisfies the differentiability and convexity requirements, so that, in particular, the multivariate standard Gaussian distribution is covered. Moreover, also `volcano-like settings' are feasible, e.g. consider $\phi(r)=\frac{r^2}{2}-r$, where the target density $p(x)=\exp(-\phi(\norm{x}))$ attains its maximal values on $\sph^{d-1}$ and therefore has not just a single peak.

In the second main result we change the perspective in allowing heavy-tailed scenarios, while keeping the rotational invariance.

\begin{theorem} \label{Thm:GPSS_gap_ht}
	Let $G = \R^d$ for some $d \geq 2$. Assume that the target distribution $\nu$ on $(\R^d,\B(\R^d))$ admits a Lebesgue density $p \colon \R^d \ra \ooint{0}{\infty}$ of the form
	\begin{equation*}
		p(x)
		= \psi(\norm{x})^{-(d+m)} ,
		\qquad x \in \R^d
	\end{equation*}
	for a constant $m \in \ooint{2}{\infty}$ and a function $\psi \colon \coint{0}{\infty} \ra \ooint{0}{\infty}$ that is twice differentiable, strictly increasing and convex. Then the transition kernel $H$ of GPSS for $p$ is reversible w.r.t.~$\nu$ and satisfies
	\begin{equation*}
		\gap_{\nu}(H)
		\geq \frac{m-1}{16m},
	\end{equation*}
	regardless of how one chooses the hyperparameter $\mathsf{w} > 0$ within the radius update, cf. Algorithm~\ref{Alg:rad_up}.
\end{theorem}

Given that the densities $p$ covered by Theorem \ref{Thm:GPSS_gap_ht} still depend on the dimension $d$ through their exponent $-(d+m)$, treating the result as a certificate of dimension-independence may seem unwarranted. To clarify this, we note that for any $m > 2$ and $\sigma^2 > 0$, the functional input $\psi(r) := (1 + \tfrac{1}{m \sigma^2} r^2)^{1/2}$ turns the target distribution into $\nu = t_m(\fatzero, \sigma^2 I_d)$, a multivariate $t$-distribution with $m$ degrees of freedom, location parameter $\fatzero \in \R^d$ and scale matrix ${\sigma^2 I_d \in \R^{d \times d}}$. Moreover, by construction, the key statistical properties of multivariate $t$-distributions remain consistent across dimensions $d$ if the degrees of freedom $m$ are kept fixed. Hence, the presence of $d$ in the exponent of $p$ is actually necessary to facilitate a reasonable scaling of the target densities with $d$, which justifies treating Theorem \ref{Thm:GPSS_gap_ht} as a dimension-independent performance guarantee for GPSS.

Both theorems are restricted to rotationally invariant targets. This class includes the standard Gaussian and multivariate $t$-distributions, which are common test cases for the dimension dependence of MCMC methods, see e.g.~\cite{RGG97_scaling,Kamatani_MpCN}. In Section~\ref{SubSec:dim_indep_experiments}, we illustrate the theorems numerically. There, the number of target density evaluations per effective sample of GPSS stays roughly constant across all tested dimensions, whereas that of hit-and-run uniform slice sampling grows at least linearly with $d$. Beyond rotational invariance, we consider heavy-tailed posteriors that arise in Bayesian logistic regression for linearly separable data. For these, GPSS combined with the parallel affine transformation tuning of \cite{PATT} achieves the lowest number of target density evaluations per effective sample among the samplers considered, but its efficiency drops considerably for barely separable data, which we tentatively attribute to a strong directional concentration of the posterior.

We now review the related literature on dimension-independent convergence guarantees, on slice sampling and on heavy-tailed targets, and then place our results in this context.

\paragraph*{Dimension-independent guarantees for MCMC}
Dimension-independent convergence guarantees, in particular spectral gap bounds, for implementable MCMC methods are rare. Most of them concern targets with a density w.r.t.\ a Gaussian reference measure, for which the sampling problem is well posed on an infinite-dimensional Hilbert space and dimension independence is inherited from there. The prototypical example is the \textit{preconditioned Crank-Nicolson Metropolis algorithm} (pCN) of \cite{pCN}, for which \cite{pCN_dim_indep} proved spectral gap bounds uniform in the discretization level. This approach has been transferred to MCMC on high-dimensional spheres by \cite{LieRudolfSprungkSullivan}. For a generalized pCN that incorporates information about the target, \cite{RudolfSprungk_gpCN} proved a positive spectral gap for targets restricted to a ball by a qualitative comparison with pCN. Directly on $\R^d$, \cite{Andrieu_Metropolis_conv} derived explicit spectral gap bounds for pCN for Gaussian measures $\mathcal{N}(0,C)$ perturbed by a convex and $L$-smooth potential, which do not depend on $d$ as long as $L\,\mathrm{tr}(C)$ stays bounded. \cite{Eberle_MALA} proved Wasserstein contraction for a semi-implicit variant of MALA applied to perturbations of $\mathcal{N}(0,I_d)$ with constants not depending explicitly on $d$. This contraction only holds on a ball, so that the resulting bounds contain additive exit terms. On a Hilbert space, \cite{BouRabee_TwoScale_coupling_HMC} obtained dimension-free contraction rates for exact, and therefore not directly implementable, preconditioned HMC. In contrast to that, GPSS does not need a Gaussian reference structure.
Further dimension-free results exploit the structure of particular models, see \cite{AscolaniZanella_Gibbs} for Gibbs samplers in Bayesian hierarchical models, \cite{Zhou_varsel} for Bayesian variable selection, and \cite{VonoPaulinDoucet} for the split Gibbs sampler under strong convexity, where the rate refers to a relaxed target. Without such structure, the spectral gap and the warm-start mixing time of Metropolis-type algorithms depend on the dimension even for strongly log-concave targets, cf. \cite{Andrieu_Metropolis_conv,Chewi_MALA}.

\paragraph*{Slice sampling}
Within slice sampling, for rotationally invariant targets that are log-concave along rays, \cite{SlavaUSS} proved that the spectral gap of the ideal uniform slice sampler is at least $1/(d+1)$. In contrast, the guarantees for polar slice sampling (PSS) in this setting do not depend on the dimension. \cite{RoRoPSS} argued that, from a suitable starting point, PSS reaches a total variation distance of $0.01$ to the target within at most $525$ iterations in any dimension, and \cite{PSS_gap} proved a spectral gap of at least $1/2$. Both of these samplers are in general not implementable.

Our analysis of the implementable GPSS combines two ingredients. Firstly, the spectral gaps of hybrid slice samplers, such as GPSS, can be bounded from below in terms of those of their ideal counterparts, as shown by \cite{LatuszynskiRudolf_HSS} and, in a more general form, by \cite{WPI_HSS}. Secondly, for rotationally invariant targets, the direction update of GPSS reduces to a geodesic random walk on the sphere, for which \cite{GSSS_contraction} proved a dimension-independent Wasserstein contraction rate.

Direct competitors of GPSS are elliptical slice sampling, introduced by \cite{ESS}, and the stereographic samplers of \cite{StereoMCMC} and \cite{AdaSSS}. For elliptical slice sampling, only geometric ergodicity, see \cite{ESS_geom_conv}, and reversibility, also on infinite-dimensional Hilbert spaces, see \cite{ESS_reversibility}, are known. The results for the stereographic samplers, namely uniform ergodicity and, for adaptive versions, convergence and a central limit theorem, do not quantify the dependence on $d$. Numerical results for elliptical slice sampling, see e.g.~\cite{PATT}, suggest that it admits a dimension-independent spectral gap for well-behaved targets. To the best of our knowledge, no theory confirming this is publicly available.

\paragraph*{Heavy-tailed targets}
For polynomially-tailed targets, random-walk-type Metropolis chains are generally not geometrically ergodic, see e.g.~\cite{JarnerTweedie_necessary,MALA_geom_ergod_conds,Livingstone_HMC_ergodicity}, but may converge at polynomial rates, see \cite{JarnerRoberts_heavy}, which can be quantified by weak Poincar\'e inequalities, see \cite{ALPW_WPI_theory}. 
Where the dependence on $d$ is explicit, the bounds are not dimension-free if the tails are kept fixed. 
For spherically symmetric scale mixtures of normals, including multivariate $t$-distributions, \cite{Kamatani_MpCN} showed that as $d\to\infty$ a variant of pCN needs linearly in $d$ many iterations for producing a non-degenerate output, compared with $d^2$ for RWM. In \cite{He_meansquare_heavy} a bound of the number of iterations for a Langevin-type algorithm to get `close to stationarity' is dimension-free for a multivariate $t$-distribution with $d+2$ degrees of freedom, but grows as $d^4$ with $3$ degrees of freedom. The stereographic projection sampler of \cite{StereoMCMC} is uniformly ergodic for a multivariate $t$-distribution if and only if the degrees of freedom are at least $d$, and the sub-Cauchy projection sampler of \cite{Grazzi_subCauchy}, which generalizes stereographic projection, is uniformly ergodic for targets with tails no heavier than Cauchy. We emphasize that both previously stated results are qualitative. Quantitative bounds have recently been derived by \cite{Milinanni_stereo_mixing}. From a warm start, they provide estimates of the number of iterations the stereographic projection sampler needs to get `close to stationarity' that grow as $d^2 \log d$ for a class of heavy-tailed targets which includes multivariate $t$-distributions with degrees of freedom of order $d$, and grow as $d \log d$ under radial symmetry and an additional curvature condition.

\paragraph*{Our results in this context}
Theorem~\ref{Thm:GPSS_gap_ht}, as far as we can tell, is the first dimension-independent spectral gap bound for an implementable MCMC method covering polynomially-tailed targets whose tail parameter $m$ does not grow with $d$. Theorem~\ref{Thm:GPSS_gap_lt} transfers the spectral gap of PSS from \cite{PSS_gap} to GPSS.

The remainder of the paper is structured as follows. In Section \ref{Sec:prelim}, we provide some background on the broader slice sampling frameworks underlying GPSS, as well as more details on GPSS and the spectral gap. In the subsequent Section \ref{Sec:main_res}, we outline the proof principle of our main results, while postponing all the technical details to Appendices \ref{App:proofs_tech_lems} and \ref{App:PSS_gap_ht}. This is followed by Section~\ref{Sec:experiments}, where we present the numerical experiments. We conclude with a brief discussion of open questions and future work in Section \ref{Sec:discussion}.

\section{Preliminaries} \label{Sec:prelim}

\subsection{Ideal and Hybrid Slice Sampling} \label{SubSec:ISS_HSS}

We give background on the general slice sampling framework behind GPSS, namely the ideal and hybrid setting. \textit{Ideal slice sampling} (ISS) is an MCMC method that addresses a general sampling problem on a $\sigma$-finite measure space $(G,\B(G),\xi)$. Here $\xi$ is considered as reference measure and the target distribution $\nu$ on $(G,\B(G))$ is defined through an (unnormalized) density $\varrho \colon G \ra \ooint{0}{\infty}$ relative to $\xi$, i.e.,
\begin{equation}
	\nu(A)
	= \frac{\int_A \varrho(x) \xi(\d x)}{\int_G \varrho(x) \xi(\d x)} ,
	\qquad A \in \B(G) .
	\label{Eq:target_via_ref_measure}
\end{equation}
For well-definedness of $\nu$ we assume $\int_G \varrho \;\d \,\xi \in \ooint{0}{\infty}$.
Let $\sup \varrho := \sup_{x \in G} \varrho(x)$ and define the super-level set (or \textit{slice}) of $\varrho$ at threshold $t \in \ooint{0}{\sup \varrho}$ by
\begin{equation*}
	L(\varrho,t)
	:= \{x \in G \colon \varrho(x) > t\}.
\end{equation*}
A transition of ISS relies on the normalized restrictions of $\xi$ to sets like $L(\varrho,t)$. We assume that $\sup \varrho$ coincides with the essential supremum norm of $\varrho$ w.r.t.~$\xi$, that is, we require\footnote{
	This is a weak constraint, since if a given $\varrho$ does not satisfy it, one can instead consider 
	\begin{equation*}
		\widetilde{\varrho}(x)
		:= \min\{\varrho(x), \esssup \varrho\} ,
		\qquad x \in G ,
	\end{equation*}
	which only differs from $\varrho$ on a $\xi$-null set and thus induces the same distribution $\nu$.}
$\sup \varrho = \esssup \varrho$, where
\begin{equation*}
	\esssup \varrho
	:= \inf_{N \in \B(G), \xi(N) = 0} \; \sup_{x \in G \setminus N} \varrho(x) .
\end{equation*}
This implies that for any $t \in \ooint{0}{\sup \varrho}$ we have $\xi(L(\varrho,t))\in \ooint{0}{\infty}$, cf. \cite[Theorem 1.5(a)]{PhilipDiss}, such that the aforementioned normalized restriction
\begin{equation}
	\label{Eq:nzd_restr}
	\xi_t(A)
	:= \frac{\xi(A \cap L(\varrho,t))}{\xi(L(\varrho,t))}
	\qquad A \in \B(G)
\end{equation}
is well-defined.

Now we describe the ISS transition mechanism that gives rise to a Markov chain $(X_n)_{n \in \nat_0}$ on $(G,\B(G))$. Algorithmically, an iteration of ISS from $X_n = x \in G$ to $X_{n+1}$ proceeds by the following steps:
\begin{longlist}
	\item $T$-Update: Draw $T \sim \U_{\ooint{0}{\varrho(x)}}$, call the result $t$.
	\item $X$-Update: Draw $X_{n+1} \sim \xi_t$.
\end{longlist}
Obviously, the Markov chain's transition kernel, say $\I\colon G \times \B(G) \to \ccint{0}{1}$,
can be expressed as 
\begin{equation} 
	\I(x, A)
	:= \int_0^{\varrho(x)}\xi_t(A)\, \U_{\ooint{0}{\varrho(x)}} (\d t) ,
	\qquad x \in G, A \in \B(G) .
	\label{Eq:ISS_kernel}
\end{equation}

Although the generality and conceptual simplicity of ISS are appealing, it is mostly not feasible to be used in applications, since the slices $L(\varrho,t)$ are typically complicated. This renders exact sampling from $\xi_t$ impractical, such that the $X$-update of ISS cannot be efficiently performed. Instead, feasibly implementable slice samplers often operate within the \textit{hybrid slice sampling} (HSS) framework, which to some extent aims to mimic ISS. Let us emphasize that, despite this limitation, ISS is significant, as the properties of its kernel strongly govern those of the HSS methods that emulate it.

With the same objects as for ISS, we require for HSS additionally for each ${t \in \ooint{0}{\sup \varrho}}$ an \textit{on-slice kernel} $H_t$, more precisely, a transition kernel ${H_t \colon L(\varrho,t) \times \B(L(\varrho,t)) \to \ccint{0}{1}}$ which has $\xi_t$ as invariant distribution. The idea is to substitute in the $X$-update of ISS the $\xi_t$ sampling by performing a transition according to $H_t$. For notational convenience, $H_t$ is extended to the domain $L(\varrho,t) \times \B(G)$ by
\begin{equation*}
	H_t(x, A)
	:= H_t(x, A \cap L(\varrho,t)) ,
	\qquad x \in L(\varrho,t), A \in \B(G).
\end{equation*}
Now we describe the HSS transition mechanism that (also) gives rise to a Markov chain $(X_n)_{n \in \nat_0}$ on $(G,\B(G))$. Algorithmically, an iteration of HSS from $X_n=x \in G$ to $X_{n+1}$ proceeds by the following steps:
\begin{longlist}
	\item $T$-Update: Draw $T \sim \U_{\ooint{0}{\varrho(x)}}$, call the result $t$.
	\item $X$-Update: Draw $X_{n+1} \sim H_{t}(x,\cdot)$.
\end{longlist}
Again the Markov chain's transition kernel, say $H \colon G\times\B(G) \to \ccint{0}{1}$, can be explicitly written down as 
\begin{equation}
	H(x, A)
	:= \int_0^{\varrho(x)} H_t(x, A) \;\U_{\ooint{0}{\varrho(x)}}(\d t),
	\qquad x \in G, A \in \B(G) .
	\label{Eq:HSS_kernel}
\end{equation}

We now discuss how GPSS fits into the provided settings. For this we introduce \textit{polar slice sampling} (PSS), initially proposed by \cite{RoRoPSS}, which is ISS on $G \subseteq \R^d$ with $\lambda_d(G) > 0$ (where $\lambda_d$ denotes the Lebesgue measure on $\R^d$) and reference measure $\xi := \zeta$, defined in \eqref{Eq:PSS_ref_measure}. By the polar coordinates formula, see Proposition~\ref{Prop:polar_coords} below, with $t\in\ooint{0}{\sup \varrho}$ and $A\in\B(G)$ the normalized restriction $\zeta_t$ can alternatively be written as
\begin{align}
	\zeta_{t}(A) 
	\notag
	&= \frac{\int_{A \cap L(\varrho,t)} \norm{x}^{1-d} \, \d x}{\int_{L(\varrho,t)} \norm{x}^{1-d} \, \d x} 
	= \frac{\int_{\sph^{d-1}} \int_0^{\infty} \ind_{A \cap L(\varrho,t)}(r \theta)\, \d r\, \U_{\sph^{d-1}}(\d \theta)}{\int_{\sph^{d-1}} \int_0^{\infty} \ind_{L(\varrho,t)}(r \theta)\, \d r\, \U_{\sph^{d-1}}(\d \theta)} \\ 
	& = \frac{(\lambda_1 \otimes \U_{\sph^{d-1}})(\{ (r,\theta)\in \ooint{0}{\infty}\times \sph^{d-1} \colon r\theta \in A\cap L(\varrho,t)\})}{(\lambda_1 \otimes \U_{\sph^{d-1}})(\{ (r,\theta)\in \ooint{0}{\infty}\times \sph^{d-1} \colon r\theta \in L(\varrho,t)\})} . 
	\label{Eq:xi_t_Gibbs_motivation}
\end{align}
Hence the PSS $X$-update, which draws from the normalized restriction $\zeta_t$, can be interpreted as sampling from $L(\varrho,t)$ uniformly in polar coordinates.
Now we argue that GPSS is an HSS method based on PSS. It relies on the PSS framework, i.e., $\nu$ is determined by an unnormalized density $\varrho$ w.r.t.~the reference measure $\zeta$. Therefore, within GPSS the intention is to use `on-slice transition kernels' $H_t$ that have $\zeta_t$, used in the $X$-update of PSS, as stationary distribution. The `polar representation' of $\zeta_t$ in \eqref{Eq:xi_t_Gibbs_motivation} motivates to do this in a Gibbsian fashion: Firstly, by keeping the radius $r$ fixed and updating the direction $\theta$ according to the resulting conditional distribution, which yields a new direction $\widetilde{\theta}$. Secondly, by keeping $\widetilde{\theta}$ fixed and updating $r$ according to the corresponding conditional. Both conditionals are uniform distributions, denoted $\U_{\Lsph(\varrho,t,r)}$ and $\U_{\Lray(\varrho,t,\widetilde{\theta})}$, one on a subset of $\sph^{d-1}$, the \textit{spherical slice}
\begin{equation*}
	\Lsph(\varrho,t,r) := \{\theta \in \sph^{d-1} \colon r \theta \in L(\varrho, t)\} ,
\end{equation*}
and the other one on a subset of the non-negative reals, the \textit{ray slice}
\begin{equation*}
	\Lray(\varrho,t,\widetilde{\theta}):=\{r \in \coint{0}{\infty} \colon r \widetilde{\theta} \in L(\varrho, t) \} .
\end{equation*}
Within GPSS, the direction update targets $\U_{\Lsph(\varrho,t,r)}$ and the radius update targets $\U_{\Lray(\varrho,t,\widetilde{\theta})}$ in such a way that the resulting `on-slice transition kernel' exhibits $\zeta_t$ as its invariant distribution, as desired.

\begin{remark}
	This also explains why GPSS (as formulated in Section~\ref{Sec:intro}) transforms the given Lebesgue density $p$ rather than using it directly. By turning it into a density $\varrho := Z(p)$ relative to $\zeta$, it facilitates the use of sampling mechanisms that imitate uniform distributions over polar coordinates (or at least over their components), cf. the `polar representation' of $\zeta_t$ in \eqref{Eq:xi_t_Gibbs_motivation}.
\end{remark}

\subsection{Spectral Gap} \label{SubSec:spectral_gap}

For a comprehensive understanding we provide further background on the spectral gap of a transition kernel.
For this let $(F,\F,\pi)$ be an arbitrary probability space and for $\pi$-integrable $f \colon F \ra \R$ let $\pi(f):=\int_F f \d\pi$ be the mean of $f$ w.r.t.~$\pi$. Moreover, by $\mathsf{L}^2(\pi)$ we denote the space of square integrable functions that is determined by the set of (equivalence classes of $\pi$-almost everywhere coinciding) functions $f \colon F \to \R$ that satisfy $\norm{f}_{\pi} := \sqrt{\pi(f^2)} < \infty$. This is a Hilbert space with corresponding inner product $\langle f, g \rangle_{\pi} := \pi(f\cdot g)$ of $f,g\in \mathsf{L}^2(\pi)$. Define $\mathsf{L}^2_0(\pi) \subseteq \mathsf{L}^2(\pi)$ as the set of all $f\in \mathsf{L}^2(\pi)$ for which $\pi(f)=0$. This can be considered as a closed subspace of $\mathsf{L}^2(\pi)$. 

Let $P\colon F \times \F \to \ccint{0}{1}$ be a generic transition kernel that is $\pi$-reversible, i.e.,
\begin{equation*}
	(\pi \otimes P)(A\times B) = (\pi \otimes P)(B\times A) ,
	\qquad A, B \in \F ,
\end{equation*}
where $(\pi \otimes P)(\d x, \d y) := P(x,\d y) \pi(\d x)$. Note that the transition kernel induces a linear operator $\mathrm{P} \colon \mathsf{L}^2(\pi) \to \mathsf{L}^2(\pi)$ by $f \mapsto \mathrm{P}f$, where $\mathrm{P} f (x) := \int_F f(y)\, P(x,\d y)$. We call it Markov operator w.r.t.~$P$. It is well known that $\pi$-reversibility of $P$ is equivalent to the operator $\mathrm{P}$ being self-adjoint and that it implies $\pi$-invariance, that is, $\pi P(A) := \int_F P(x,A)\,\pi(\d x)$ coincides with $\pi(A)$ for any $A \in \F$. Note that, by exploiting the $\pi$-stationarity, we also have $\mathrm{P} \colon \mathsf{L}^2_0(\pi) \to \mathsf{L}^2_0(\pi)$.
Define the $\mathsf{L}^2_0(\pi)$-operator norm of $\mathrm{P}\colon \mathsf{L}^2_0(\pi) \to \mathsf{L}^2_0(\pi)$ as
\begin{equation*}
	\norm{\mathrm{P}}_{\mathsf{L}^2_0(\pi) \ra \mathsf{L}^2_0(\pi)}
	:= \sup_{f \in \mathsf{L}^2_0(\pi), \norm{f}_{\pi} \leq 1} \norm{\mathrm{P} f}_{\pi},
\end{equation*}
which determines the (absolute) spectral gap of $P$ as
\begin{equation*}
	\gap_{\pi}(P)
	= 1 - \norm{\mathrm{P}}_{\mathsf{L}^2_0(\pi) \ra \mathsf{L}^2_0(\pi)} .
\end{equation*}
Furthermore, let the Dirichlet form of $P$ be given as
\begin{equation*}
	\Dir_{\pi}(P,f)
	:= \frac{1}{2} \int_F \int_F [f(x)-f(y)]^2 P(x,\d y) \pi(\d x) .
\end{equation*}
It is well known (cf. for example \citealp[Remark~6]{WPI_HSS}), that if $P$ (on top of the $\pi$-reversibility) is positive semi-definite, that is $\langle \mathrm{P}f,f \rangle_{\pi} \geq 0$ for any $f\in \mathsf{L}^2(\pi)$, then we have
\begin{equation} \label{Eq:gap_Dirichlet}
	\gap_{\pi}(P)
	= \inf_{f \in \mathsf{L}^2_0(\pi), \norm{f}_{\pi} = 1} \mathcal{E}_{\pi}(P,f) .
\end{equation}

\section{Tools and proofs of the main theorems} \label{Sec:main_res}

Both of our main theorems are proven as applications of a spectral gap inequality for ISS and HSS that was recently established by \cite{WPI_HSS} and can be formulated as follows.

\begin{proposition}[{cf.~\citealp[Corollary~13]{WPI_HSS}}] \label{Prop:gap_comparison}
	Let $\nu$ be given as in \eqref{Eq:target_via_ref_measure} with $\varrho \colon G \to \ooint{0}{\infty}$ and $\sigma$-finite reference measure $\xi$ on $(G,\B(G))$. Let $\I$ be the transition kernel of ISS, see \eqref{Eq:ISS_kernel}, and $H$ be the one of a corresponding HSS method with on-slice kernels $(H_t)_{t\in \ooint{0}{\sup \varrho}}$, see \eqref{Eq:HSS_kernel}. For any $t\in \ooint{0}{\sup \varrho}$ assume that $H_t$ is $\xi_t$-reversible (cf. \eqref{Eq:nzd_restr}) and that the induced Markov operator $\mathrm{H}_t\colon \mathsf{L}^2(\xi_t) \to \mathsf{L}^2(\xi_t)$ is positive semi-definite. Then
	\begin{equation*}
		\gap_{\nu}(H)
		\geq \Big(\inf_{t \in \ooint{0}{\sup \varrho}} \gap_{\xi_t \!}(H_t) \Big) \, \gap_{\nu}(\I) .
	\end{equation*}
\end{proposition}
\begin{proof}
	By \cite[Lemma~11]{WPI_HSS}, $H$ is $\nu$-reversible and positive semi-definite on $\mathsf{L}^2(\nu)$. Taking the infimum over all $f \in \mathsf{L}^2_0(\nu)$ with $\norm{f}_{\nu} = 1$ in \cite[Corollary~13]{WPI_HSS} and using \eqref{Eq:gap_Dirichlet} yields the claim.
\end{proof}

Now we consider again the GPSS setting, i.e., the target distribution is determined by a density of the form $\varrho = Z(p)$ w.r.t.~the polar coordinate reference measure $\zeta$, see \eqref{Eq:PSS_density_trf} and \eqref{Eq:PSS_ref_measure}. Theorems~\ref{Thm:GPSS_gap_lt} and \ref{Thm:GPSS_gap_ht} both rely on the particular structure of the function $p$. Namely, it is assumed to be rotationally invariant, i.e., it only depends on the argument $x \in \R^d$ through its Euclidean norm $\norm{x}$. This fact as well as the convexity and continuity requirements yield that the level sets $L(\varrho,t)$ used within the GPSS transition kernel for the corresponding $\varrho$ simplify substantially, as described by the following lemma, which we prove in Appendix \ref{App:proofs_tech_lems}.

\begin{lemma} \label{Lem:simplified_slice}
	Let the assumptions either of Theorem~\ref{Thm:GPSS_gap_lt} or Theorem \ref{Thm:GPSS_gap_ht} be satisfied. Then there are functions $r_{\min} \colon \ooint{0}{\sup \varrho} \ra \coint{0}{\infty}$ and $r_{\max} \colon \ooint{0}{\sup \varrho} \ra \coint{0}{\infty}$ such that for $\varrho := Z(p)$ and any $t \in \ooint{0}{\sup \varrho}$ the corresponding level set takes the form 
	\begin{equation}
		L(\varrho,t)
		= \{x \in \R^d \colon r_{\min}(t) < \norm{x} < r_{\max}(t)\} .
		\label{Eq:simplified_slice}
	\end{equation}
\end{lemma}

Inspired by this lemma, we define
\begin{equation*}
	\mathsf{I}(t)
	:= \ooint{r_{\min}(t)}{r_{\max}(t)} ,
	\qquad t \in \ooint{0}{\sup \varrho}.
\end{equation*}
Then, for any $t \in \ooint{0}{\sup \varrho}$, the spherical and ray slices used by GPSS for these targets can be expressed as
\begin{equation*}
	\Lsph(\varrho,t,r)
	= \sph^{d-1} ,
	\qquad r \in \mathsf{I}(t)
\end{equation*}
and
\begin{equation*}
	\Lray(\varrho,t,\theta)
	= \mathsf{I}(t) ,
	\qquad \theta \in \sph^{d-1} .
\end{equation*}

By the fact that $\Lsph(\varrho,t,r) = \sph^{d-1}$, the loop in Algorithm~\ref{Alg:dir_up} terminates right away, such that the direction update of GPSS w.r.t.~$\varrho$ follows a natural \textit{geodesic random walk} (GRW). The transition mechanism of the latter from $\theta\in\sph^{d-1}$ to $\widetilde{\theta}\in \sph^{d-1}$ can be represented as follows
\begin{longlist}
	\item Draw $\mathcal{T} \sim \U_{\sph^{d-2}_{\theta}}$, call the result $\tau$. 
	\item Draw $\widetilde{W}\sim \U_{\coint{0}{2 \uppi}}$, call the result $\widetilde{\omega}$ and return $\widetilde{\theta} := \gamma_{\theta,\tau}(\widetilde{\omega}).$
\end{longlist}
The corresponding transition kernel of the GRW, which is required in our analysis and proofs, takes the form 
\begin{equation}
	Q(\theta, A)
	:= \int_{\sph^{d-2}_{\theta}} \int_0^{2 \uppi} \ind_A(\gamma_{\theta, \tau}(\omega))\, \U_{\coint{0}{2 \uppi}}(\d \omega) \, \U_{\sph^{d-2}_{\theta}} (\d \tau) ,
	\label{Eq:GRW_kernel}
\end{equation}
where $\theta \in \sph^{d-1}$, $A \in \B(\sph^{d-1})$. 
We use the decomposition of the on-slice kernel $H_t$ of GPSS for $\varrho$ into transition kernels $\UD$ and $\UR$ on $L(\varrho,t) \times \B(L(\varrho,t))$ corresponding to direction and radius update, so that $H_t$ is given by the composition $H_t = \UD \UR$. Here $\UD$ can be written as
\begin{equation*}
	\UD(r \theta, A)
	= \int_{\sph^{d-1}} \ind_A(r \tilde{\theta}) Q(\theta, \d \tilde{\theta}) ,
\end{equation*}
where $r \in \mathsf{I}(t)$, $\theta \in \sph^{d-1}$ and $A \in \B(L(\varrho,t))$.

The radius update simplifies further. Namely, by the fact that each ray slice must be a single interval, the stepping-out and shrinkage procedures applied to it amount to uniform sampling from that interval, such that
\begin{equation*}
	\UR(r \theta, A)
	= \int_{\mathsf{I}(t)} \ind_A(\tilde{r} \theta)\, \U_{\mathsf{I}(t)}(\d \tilde{r}).
\end{equation*}
Plugging the representations for $\UD$ and $\UR$ into $H_t = \UD \UR$, we arrive at an appreciably simplified formula for the on-slice kernel, namely
\begin{equation}
	H_t(r \theta, A)
	= \int_{\sph^{d-1}} \int_{\mathsf{I}(t)} \ind_A(\tilde{r} \tilde{\theta})\, \U_{\mathsf{I}(t)}(\d\tilde{r}) \, Q(\theta, \d \tilde{\theta}) ,
	\label{Eq:GPSS_OS_kernel_for_rot_inv}
\end{equation}
where $r \in \mathsf{I}(t)$, $\theta \in \sph^{d-1}$, $A \in \B(L(\varrho,t))$.

Let us emphasize that for the latter representation we only used that, in the scenarios of Theorems~\ref{Thm:GPSS_gap_lt} and \ref{Thm:GPSS_gap_ht}, for any $t \in \ooint{0}{\sup \varrho}$ and $\theta \in \sph^{d-1}$ the ray slice $\Lray(\varrho,t,\theta) = \mathsf{I}(t)$ is a single interval and, for any $r \in \mathsf{I}(t)$, the spherical slice satisfies $\Lsph(\varrho,t,r) = \sph^{d-1}$. In particular, \eqref{Eq:GPSS_OS_kernel_for_rot_inv} does not depend on the hyperparameter $\mathsf{w}$ of the radius update.
In this framework, we now verify all requirements for applying Proposition~\ref{Prop:gap_comparison} with reference measure $\xi = \zeta$, normalized restrictions $\xi_t = \zeta_t$ and on-slice kernels $H_t$ given by \eqref{Eq:GPSS_OS_kernel_for_rot_inv}. Namely, we show the following:
\begin{enumerate}[(a)] \setlength{\itemsep}{1ex}
	\item \label{EnumItem:on-slice_rev}
	\emph{On-slice reversibility of $H_t$:} For any $t\in\ooint{0}{\sup\varrho}$ the on-slice kernel $H_t$ from \eqref{Eq:GPSS_OS_kernel_for_rot_inv} is reversible w.r.t.~$\zeta_t$. Let us emphasize that for $H_t$ of a general GPSS instance beyond the settings of Theorems~\ref{Thm:GPSS_gap_lt} and \ref{Thm:GPSS_gap_ht} this is not necessarily true.
	\item \label{EnumItem:positivity+gap_bounds}
	\emph{On-slice positive semi-definiteness and spectral gap lower bound of $H_t$:} For any ${t \in \ooint{0}{\sup\varrho}}$, the Markov operator $\mathrm{H}_t \colon \mathsf{L}^2(\zeta_t) \ra \mathsf{L}^2(\zeta_t)$ satisfies $\langle \mathrm{H}_t f, f\rangle_{\zeta_t} \geq 0$ for all $f\in \mathsf{L}^2(\zeta_t)$, and we have $\inf_{t\in\ooint{0}{\sup\varrho}} \gap_{\zeta_t}(H_t) \geq \frac{1}{8}$.
	\item \label{EnumItem:ISS_gap_bounds}
	\emph{Spectral gap lower bound of ISS:} The transition kernel $\I$ of the ISS underlying GPSS, which is PSS, satisfies $\gap_{\nu}(\I)\geq \frac{1}{2}$ in the setting of Theorem~\ref{Thm:GPSS_gap_lt} and $\gap_{\nu}(\I)\geq \frac{m-1}{2m}$ in the setting of Theorem~\ref{Thm:GPSS_gap_ht}.
\end{enumerate}
These points are verified one after another.

\paragraph*{Verification of \eqref{EnumItem:on-slice_rev}}
Since the GRW kernel $Q$ from \eqref{Eq:GRW_kernel} coincides with the transition kernel of geodesic slice sampling on the sphere with target distribution $\U_{\sph^{d-1}}$, the general reversibility result for the latter, see \cite[Proposition~15]{GSSS}, implies that $Q$ is $\U_{\sph^{d-1}}$-reversible. From this we infer that each of the simplified on-slice kernels \eqref{Eq:GPSS_OS_kernel_for_rot_inv} is reversible w.r.t.~$\zeta_t$. For the sake of completeness, we provide a proof of the following lemma in Appendix \ref{App:proofs_tech_lems}.

\begin{lemma} \label{Lem:OS_reversibility}
	For any $t \in \ooint{0}{\sup \varrho}$, the GPSS on-slice kernel $H_t$ from \eqref{Eq:GPSS_OS_kernel_for_rot_inv} is reversible w.r.t.~$\zeta_t$.
\end{lemma}

\paragraph*{Verification of \eqref{EnumItem:positivity+gap_bounds}}
We reduce the positive semi-definiteness and the spectral gap of the on-slice kernels $H_t$ to the corresponding properties of the GRW kernel $Q$. For this we establish two technical lemmas, which are proven in Appendix \ref{App:proofs_tech_lems}. The first one relates $\mathrm{H}_t$ and $\mathrm{Q}$ by averaging over the radius component.

\begin{lemma} \label{Lem:GPSS_OS_to_GRW} 
	For any $t \in \ooint{0}{\sup \varrho}$, define an operator $\URproj \colon \mathsf{L}^2(\zeta_t) \ra \mathsf{L}^2(\U_{\sph^{d-1}})$ by
	\begin{equation*}
		\URproj f (\theta)
		:= \int_{\mathsf{I}(t)} f(r \theta) \, \U_{\mathsf{I}(t)}(\d r) ,
		\qquad f \in \mathsf{L}^2(\zeta_t),\; \theta \in \sph^{d-1} .
	\end{equation*}
	Note that $\URproj$ is the Markov operator induced by the radius update kernel $\UR$, read as a function of $\theta$ only, since $\int_{L(\varrho,t)} f(y)\, \UR(r\theta,\d y)$ does not depend on $r$. Then the Markov operators $\mathrm{Q} \colon \mathsf{L}^2(\U_{\sph^{d-1}}) \ra \mathsf{L}^2(\U_{\sph^{d-1}})$ and $\mathrm{H}_t \colon \mathsf{L}^2(\zeta_t) \ra \mathsf{L}^2(\zeta_t)$ induced by the transition kernels \eqref{Eq:GRW_kernel} and \eqref{Eq:GPSS_OS_kernel_for_rot_inv} satisfy
	\begin{equation}
		\langle \mathrm{H}_t f_1, f_2 \rangle_{\zeta_t}
		= \langle \mathrm{Q} \, \URproj f_1, \URproj f_2 \rangle_{\U_{\sph^{d-1}}} ,
		\qquad f_1, f_2 \in \mathsf{L}^2(\zeta_t) ,
		\label{Eq:GPSS_OS_inner_product_identity}
	\end{equation}
	and consequently also
	\begin{equation}
		\gap_{\zeta_t \!}(H_t)
		\geq \gap_{\U_{\sph^{d-1}} \!\!}(Q) .
		\label{Eq:gap_inequality_OS_to_GRW}
	\end{equation}
\end{lemma}

By \eqref{Eq:GPSS_OS_inner_product_identity}, it suffices to establish the positive semi-definiteness of $\mathrm{Q}$ in order to obtain it for each $\mathrm{H}_t$. This is the content of the next lemma.

\begin{lemma} \label{Lem:GRW_positive}
	The Markov operator $\mathrm{Q} \colon \mathsf{L}^2(\U_{\sph^{d-1}}) \ra \mathsf{L}^2(\U_{\sph^{d-1}})$ induced by the GRW transition kernel $Q$ from \eqref{Eq:GRW_kernel} is positive semi-definite.
\end{lemma}

By the inequality \eqref{Eq:gap_inequality_OS_to_GRW}, any lower bound on the spectral gap of the GRW kernel $Q$ is also one for the on-slice kernels $H_t$. We may thus apply \cite[Corollary~4.2]{GSSS_contraction}, which yields a dimension-independent upper bound on the Wasserstein contraction rate of $Q$. It is well-known that any such bound implies a corresponding lower bound on the spectral gap (see e.g.~\cite{Ollivier} and Proposition~\ref{Prop:contraction_to_gap} stated below). This argumentation leads to the following statement.

\begin{proposition} \label{Prop:GRW_gap}
	For $d \geq 2$, the GRW kernel $Q$ from \eqref{Eq:GRW_kernel} satisfies $\gap_{\U_{\sph^{d-1}}}(Q) \geq 1/8$.
\end{proposition}

Now \eqref{EnumItem:positivity+gap_bounds} follows by combining the three previous results. For any $t\in\ooint{0}{\sup\varrho}$ and ${f \in \mathsf{L}^2(\zeta_t)}$, Lemma~\ref{Lem:GPSS_OS_to_GRW} and Lemma~\ref{Lem:GRW_positive} applied to $g := \URproj f \in \mathsf{L}^2(\U_{\sph^{d-1}})$ yield
\begin{equation*}
	\langle \mathrm{H}_t f, f \rangle_{\zeta_t}
	= \langle \mathrm{Q} \, \URproj f, \URproj f \rangle_{\U_{\sph^{d-1}}} 
	= \langle \mathrm{Q} g, g \rangle_{\U_{\sph^{d-1}}} 
	\geq 0 , 
\end{equation*}
whereas Lemma~\ref{Lem:GPSS_OS_to_GRW} and Proposition~\ref{Prop:GRW_gap} yield
\begin{equation*}
	\inf_{t \in \ooint{0}{\sup \varrho}} \gap_{\zeta_t}(H_t)
	\geq \gap_{\U_{\sph^{d-1}}}(Q) 
	\geq 1/8. 
\end{equation*}

\paragraph*{Verification of \eqref{EnumItem:ISS_gap_bounds}}
It remains to bound the spectral gap of PSS, the ISS variant underlying GPSS. In the light-tailed setting, we can apply \cite[Theorem~3.13]{PSS_gap}, which yields the following result.

\begin{theorem} \label{Thm:PSS_gap_lt}
	In the setting of Theorem \ref{Thm:GPSS_gap_lt}, the transition kernel $\I$ of PSS for target Lebesgue density $p$ satisfies $\gap_{\nu}(\I) \geq 1/2$. 
\end{theorem}
\begin{proof}
	Since $p$ is assumed to be a density, hence integrable, we have $\lim_{r \ra \infty} \phi(r) = \infty$, as required in \citet[Theorem~3.13]{PSS_gap}. Hence the statement follows from the unbounded case $\kappa = \infty$ considered therein.
\end{proof}

For the heavy-tailed setting, we prove the following result in Appendix \ref{App:PSS_gap_ht}.

\begin{theorem} \label{Thm:PSS_gap_ht}
	In the setting of Theorem \ref{Thm:GPSS_gap_ht}, the transition kernel $\I$ of PSS for target Lebesgue density $p$ satisfies $\gap_{\nu}(\I) \geq \tfrac{m-1}{2m}$.
\end{theorem}

Theorem~\ref{Thm:PSS_gap_lt} and Theorem~\ref{Thm:PSS_gap_ht} together show \eqref{EnumItem:ISS_gap_bounds}.

Having verified \eqref{EnumItem:on-slice_rev}--\eqref{EnumItem:ISS_gap_bounds}, we can prove both main results at once.
\begin{proof}[Proofs of Theorems \ref{Thm:GPSS_gap_lt} and \ref{Thm:GPSS_gap_ht}]
	By \eqref{EnumItem:on-slice_rev} and \eqref{EnumItem:positivity+gap_bounds}, all assumptions of Proposition~\ref{Prop:gap_comparison} are satisfied for GPSS, viewed as HSS with on-slice kernels $(H_t)_{t \in \ooint{0}{\sup \varrho}}$ whose underlying ISS variant is PSS. In particular, by \cite[Lemma~11]{WPI_HSS} the GPSS transition kernel $H$ is $\nu$-reversible. Proposition~\ref{Prop:gap_comparison} combined with the bounds from \eqref{EnumItem:positivity+gap_bounds} and \eqref{EnumItem:ISS_gap_bounds} yields, in the light-tailed setting of Theorem~\ref{Thm:GPSS_gap_lt},
	\begin{equation*}
		\gap_{\nu}(H)
		\geq \frac{1}{8} \cdot \frac{1}{2}
		= \frac{1}{16} ,
	\end{equation*}
	and in the heavy-tailed setting of Theorem~\ref{Thm:GPSS_gap_ht},
	\begin{equation*}
		\gap_{\nu}(H)
		\geq \frac{1}{8} \cdot \frac{m-1}{2m}
		= \frac{m-1}{16m} .
	\end{equation*}
	Since \eqref{Eq:GPSS_OS_kernel_for_rot_inv} does not depend on $\mathsf{w}$, both bounds hold regardless of the choice of $\mathsf{w} > 0$, as claimed in the respective theorems.
\end{proof}

\section{Numerical Experiments} \label{Sec:experiments}

Finally, we complement our theoretical results by numerical experiments. We first illustrate the dimension-independent performance of GPSS for regular targets covered by Theorems~\ref{Thm:GPSS_gap_lt} and \ref{Thm:GPSS_gap_ht}. Then, we turn to Bayesian logistic regression. For a light-tailed coreset target, we observe that within the parallel affine transformation tuning (PATT) framework of \cite{PATT} GPSS performs comparably to state-of-the-art samplers, and we attribute this to the transformed target being `close' to the setting of Theorem~\ref{Thm:GPSS_gap_lt}. For heavy-tailed targets, which are not covered by the previous experiments in \cite{GPSS,PATT}, we identify scenarios in which the performance of GPSS deteriorates, and we provide a possible explanation.

In the interest of reproducibility, the source code for all of our numerical experiments has been made available on GitHub\footnote{\href{https://github.com/Philip-Schaer/GPSS_dim-indep_experiments}{https://github.com/Philip-Schaer/GPSS\_dim-indep\_experiments}}.

\subsection{Illustrations of Dimension-Independent Performance} \label{SubSec:dim_indep_experiments}

To illustrate that GPSS performs dimension-independently for the distributions covered by our main results, we apply it to two targets, a light-tailed and a heavy-tailed one, each for several different choices of the dimension $d$.
To represent the light-tailed case covered by Theorem \ref{Thm:GPSS_gap_lt}, we consider
\begin{equation}
	p(x)
	:= \exp(-\frac{1}{3} \norm{x}^3) ,
	\qquad x \in \R^d ,
	\label{Eq:dim_indep_experiment_lt}
\end{equation}
and run simulations for $d=2^1,2^2,\dots,2^8$. For the heavy-tailed case covered by Theorem~\ref{Thm:GPSS_gap_ht}, we consider the standard multivariate $t$-distribution with $m = 3$ degrees of freedom and density
\begin{equation}
	p(x)
	:= \bigg(\! 1 + \frac{1}{3} \norm{x}^2\bigg)^{-(d+3)/2} ,
	\qquad x \in \R^d ,
	\label{Eq:dim_indep_experiment_ht}
\end{equation}
for which we run simulations in dimensions $d=2^1,2^2,\dots,2^7$.

For each dimension $d$, we compute GPSS's \textit{target density evaluations per effective sample} (TDE/ES). Since this quantity weighs sample quality (measured via autocorrelations) against computational cost (measured via evaluations of the target density), it summarizes the sampler's overall performance for each target. For more details on how we compute the TDE/ES, see Appendix~\ref{SubApp:performance_metrics}. By Theorems~\ref{Thm:GPSS_gap_lt} and \ref{Thm:GPSS_gap_ht}, the spectral gap of GPSS is bounded away from zero uniformly in $d$. Since the integrated autocorrelation time of a reversible Markov chain is bounded by twice the inverse of its spectral gap (cf.~\citealp[Proposition~3.26 and Corollary~3.27]{DanielDiss}), the integrated autocorrelation times entering TDE/ES are therefore also bounded uniformly in $d$.

The dimension-independent performance of GPSS for the targets \eqref{Eq:dim_indep_experiment_lt} and \eqref{Eq:dim_indep_experiment_ht} is remarkable. To emphasize this, we also evaluate \textit{hit-and-run uniform slice sampling} (HRUSS) in the same settings. HRUSS is an HSS method that combines the stepping-out and shrinkage procedures of \cite{Neal_HUSS} with the hit-and-run algorithm of \cite{HR_uni} (see e.g.~\citealp[Section~29.7]{MacKay}). Roughly speaking, HRUSS performs its $X$-update by randomly choosing a straight line through the current state and moving along it by means of stepping-out and shrinkage. We choose HRUSS for comparison since it is a hybrid slice sampler that relies on stepping-out and shrinkage, like GPSS, but uses a different reference measure.

\begin{figure}
	\includegraphics[width=0.475\textwidth]{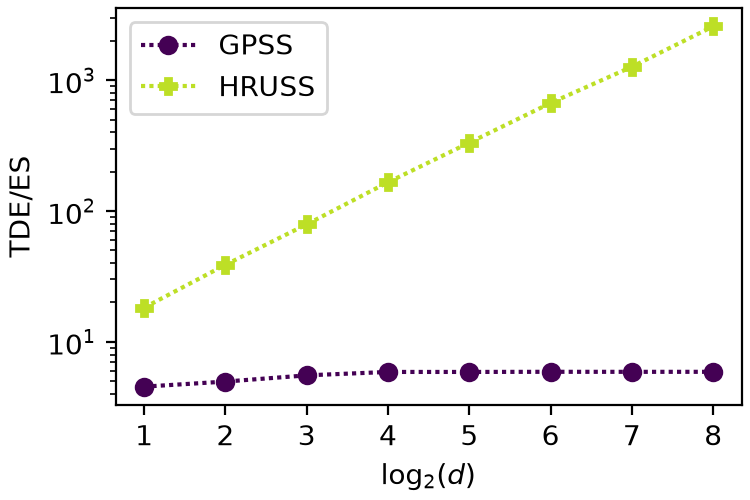}
	\quad
	\includegraphics[width=0.475\textwidth]{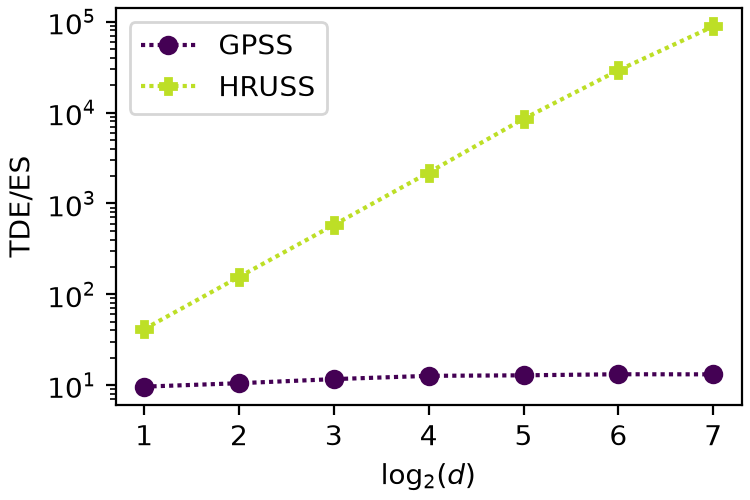}
	\caption{Performance summaries for the numerical experiments on the dimension-independence of GPSS, showing the TDE/ES of GPSS and HRUSS against the dimension $d$ (log scale). The plot on the left depicts the results for the light-tailed target density \eqref{Eq:dim_indep_experiment_lt}, whereas the one on the right shows the results for the heavy-tailed target density \eqref{Eq:dim_indep_experiment_ht}.}
	\label{Fig:dim_indep_experiments}
\end{figure}

The results of both experiments are presented in Figure \ref{Fig:dim_indep_experiments}. In the light-tailed case, the TDE/ES of GPSS is approximately $6$ across all dimensions, whereas that of HRUSS increases roughly linearly, from about $18$ for $d = 2$ to about $2600$ for $d = 256$. In the heavy-tailed case, the TDE/ES of GPSS quickly stabilizes around $13$, whereas that of HRUSS grows super-linearly from about $40$ for $d = 2$ to around $89\,000$ for $d = 128$. We emphasize that this discrepancy is purely a matter of sample quality. For both methods, the computational cost (in terms of TDE) is controlled across dimensions through adequate choices of their respective hyperparameters. But while GPSS also manages to maintain its sample quality, HRUSS does not.

\subsection{Bayesian Coreset Logistic Regression}

Next, we run an experiment on Bayesian logistic regression for the \textit{CoverType} data set of \cite{CoverTypeURL}. As this data set contains $N = 581\,012$ data points with $54$-dimensional feature vectors, performing ordinary Bayesian logistic regression for it is computationally prohibitive. Hence we apply the \textit{Bayesian coreset algorithm} of \cite{BCLR} to approximate the full data set by a small weighted subset. We impose an isotropic Gaussian prior with mean zero and covariance matrix $d^{-1} I_d$. The log target density of this \textit{Bayesian coreset logistic regression} (BCLR) setting therefore takes the form
\begin{equation}
	\log(p(x))
	= - \frac{d}{2} \norm{x}^2 - \sum_{i=1}^M \beta_i \log\!\big(1 + \exp\!\big(\! -\langle c^{(i)}, x\rangle\big)\big) ,
	\qquad x \in \R^d
	\label{Eq:BCLR_target}
\end{equation}
for $M = 2377$ and $d = 53$ (after preprocessing), with weights $\beta_i > 0$ and combined data vectors $c^{(i)} \in \R^d$, $i \in \{1,\dots,M\}$. For more details, see Appendix \ref{SubApp:BCLR_target} below.

To evaluate the sampling performance, we compute TDE/ES and the number of \textit{effective samples per second of wall-clock runtime} (ES/s). We also report three underlying quantities, namely \textit{target density evaluations per iteration} (TDE/it), \textit{samples per second} (Samples/s) and the \textit{mean integrated autocorrelation time} (mean IAT); see Appendix~\ref{SubApp:performance_metrics} for details.

Since this target distribution is neither centered at the origin nor close to being rotationally invariant, prior experience suggests that GPSS would not work well here cf.~\cite[Appendix E]{GPSS}. We therefore consider GPSS within the PATT framework of \cite{PATT}. Roughly speaking, PATT runs an ensemble of chains in parallel and, at prescribed iterations throughout the run, pools their samples to adaptively learn the mean and covariance of the target distribution. The learned mean and covariance define an affine transformation under which the target has approximately zero mean and identity covariance, and is thus closer to being rotationally invariant. Applying GPSS to the transformed target instead of the original one can substantially improve performance (see \citealp{PATT}). We refer to the resulting sampler as PATT-GPSS.

Due to the light tails of the BCLR target, after the PATT transformation, the initial proposal interval in the radius update of GPSS typically already covers the ray slice, so that the stepping-out procedure would rarely enlarge it. We therefore disable stepping-out after the ATT phase (cf.~Appendix \ref{SubApp:samplers_settings}), that is, we start the shrinkage procedure right after placing the initial interval around the current radius. This changes the transition kernel only negligibly, but substantially reduces the computational cost per iteration.

For comparison, we also run three other samplers. On the one hand, we apply the PATT framework to \textit{stereographic slice sampling} (SSS) \citep{AdaSSS} and HRUSS, resulting in PATT-SSS and PATT-HRUSS. On the other hand, we run the \textit{No-U-Turn Sampler} (NUTS) of \cite{NUTS}, as implemented by the probabilistic programming environment \textit{Stan}\footnote{\href{https://mc-stan.org/}{https://mc-stan.org/}}, which is often considered the state of the art in MCMC sampling.

Notably, we let Stan's NUTS use a dense \textit{mass matrix}, so that, like the PATT samplers, it adapts to the target covariance during its warm-up phase. In contrast, the experiments in \cite{GPSS,PATT} ran NUTS with diagonal mass matrices only, due to restrictions of the Python interface \texttt{pystan} used there\footnote{The present experiments instead use the interface \texttt{cmdstanpy}, which supports dense mass matrices.}.

\begin{table*}
	\caption{Performance metrics for the numerical experiment on the BCLR target \eqref{Eq:BCLR_target}.}
	\label{Tab:BCLR}
	\begin{tabular}{@{}lrrrrr@{}}
		\hline
		Sampler		& TDE/it	& Samples/s	& IAT		& TDE/ES	& ES/s \\
		\hline
		PATT-GPSS 	& 3.97		& 14735		&   2.13 	&   8.44 	&  6925 \\
		PATT-SSS  	& 1.91		& 23793		&   1.65	&   3.16	& 14393 \\
		PATT-HRUSS	& 4.99		& 13174		& 108.95	& 544.07	&   121 \\
		Stan's NUTS & 7.10		&  5668		&   1.00	&   7.10	&  5668 \\
		\hline
	\end{tabular}
\end{table*}

The values of the aforementioned performance metrics are shown in Table \ref{Tab:BCLR}. Appendix~\ref{SubApp:BCLR_plots} additionally shows the samplers' step size distributions, as well as their estimates of the target covariance and correlation matrices.

Judging by the performance metrics, PATT-GPSS, PATT-SSS and NUTS all work very well, producing samples of high quality (mean IAT between $1.0$ and $2.2$) at low computational cost per sample. In terms of ES/s, PATT-GPSS is on par with NUTS ($6925$ versus $5668$), and PATT-SSS is about twice as efficient as both. We attribute the good performance of these three samplers to the fact that each of them uses its covariance adaptation to transform the strongly correlated target distribution (see Figure \ref{Fig:BCLR_corr_mats}) into an approximately isotropic one, for which they perform well.

In particular, after learning the target mean and covariance, PATT-GPSS applies GPSS to a transformed target with approximately zero mean and identity covariance. Intuitively, by the Bernstein-von Mises phenomenon, this transformed target is approximately standard Gaussian and thus `close' to satisfying the conditions of Theorem~\ref{Thm:GPSS_gap_lt}. The results suggest that this is sufficient for GPSS to retain its favorable behavior. In other words, PATT can extend the dimension-independence of GPSS, established for a specific class of targets, to considerably more general settings.

Furthermore, even though PATT-HRUSS also adapts to the target's strong correlations, it performs two orders of magnitude worse than the other samplers, mostly due to a correspondingly worse sample quality. This illustrates why dimension-independence of a sampler matters in practice: Although PATT transforms the target into one that is `close' to ideal for HRUSS, the inherent dimension-dependence of HRUSS substantially limits the performance of PATT-HRUSS already in dimension $d = 53$. In contrast, the other three samplers are known or expected to perform dimension-independently under ideal conditions or, in the case of NUTS, to require a number of gradient evaluations that grows at most like $d^{1/4}$ up to logarithmic factors for the standard Gaussian (cf.~\citealp{NUTS_dim_scaling}).

\subsection{Heavy-Tailed Bayesian Logistic Regression}

To obtain realistic heavy-tailed targets, we first discuss the tail behavior of Bayesian logistic regression (BLR) posteriors. Generally speaking, each parameter $x \in \R^d \setminus \{\fatzero\}$ of the logistic regression model is a normal vector of the hyperplane that constitutes the corresponding decision boundary between the two classes. Specifically, given a data point $(f^{(n)}, \ell^{(n)}) \in \R^d \times \{-1, 1\}$, $n \in \{1, \dots, N\}$, with feature vector $f^{(n)}$ and label $\ell^{(n)}$, the model predicts the label $\hat{\ell}^{(n)} \in \{-1, 1\}$ according to
\begin{equation*}
	\hat{\ell}^{(n)}
	:= \begin{cases} \nft{sign}(\langle f^{(n)}, x \rangle) & \langle f^{(n)}, x \rangle \neq 0 , \\
	1 & \langle f^{(n)}, x \rangle = 0 .
	\end{cases}
\end{equation*}
If the data set is not linearly separable, then for any $x$ there is a $k \in \{1, \dots, N\}$ such that the data point $(f^{(k)}, \ell^{(k)})$ is incorrectly classified, meaning $\ell^{(k)} \hat{\ell}^{(k)} = -1$. The corresponding likelihood term is
\begin{equation*}
	\Lambda_k(x)
	= \frac{1}{1 + \exp(-\ell^{(k)} \langle f^{(k)}, x \rangle)} 
	= \frac{1}{1 + \exp\!\big(\! -\ell^{(k)} \hat{\ell}^{(k)} \abs{\langle f^{(k)}, x \rangle} \big)} 
	= \frac{1}{1 + \exp\!\big( \abs{\langle f^{(k)}, x \rangle} \big)} . 
\end{equation*}
Since such a data point is also incorrectly classified by $r\theta$ for $\theta := x/\norm{x}$ and every $r > 0$, we obtain
\begin{equation*}
	\Lambda_k(r \theta)
	= \frac{1}{1 + \exp\,\!(\abs{\langle f^{(k)}, \theta \rangle} r)} 
\end{equation*}
for all $r \in \ooint{0}{\infty}$. If $\theta$ is not orthogonal to $f^{(k)}$, then $\abs{\langle f^{(k)}, \theta \rangle} > 0$, so that $\Lambda_k(r \theta)$ tends to zero exponentially fast as $r \ra \infty$. Since the directions orthogonal to $f^{(k)}$ form a $\U_{\sph^{d-1}}$-null set, this holds for almost all directions $\theta$. Moreover, all likelihood terms are bounded by $1$, so the overall likelihood $\Lambda(x) = \prod_{n=1}^N \Lambda_n(x)$ satisfies $\Lambda(r\theta) \le \Lambda_k(r\theta)$ and thus also decays exponentially fast as $r \ra \infty$. As a result, for any linearly inseparable data set and any bounded prior density, the BLR posterior decays at least exponentially fast in almost all directions.

Conversely, if the data set \textit{is} linearly separable, the BLR posterior can be heavy-tailed. To see this, suppose a hyperplane with unit normal vector $\theta_{\ast} \in \sph^{d-1}$ strictly separates the two classes. Then for any parameter $x = r \theta_{\ast}$ with $r > 0$, each likelihood term of the BLR model is of the form
\begin{equation*}
	\Lambda_n(r \theta_{\ast})
	= \frac{1}{1 + \exp\,\!(- \abs{\langle f^{(n)}, \theta_{\ast} \rangle} r)}
\end{equation*}
with $\abs{\langle f^{(n)}, \theta_{\ast} \rangle} > 0$, which is strictly increasing in $r$ and tends to one as $r \ra \infty$. Intuitively, if a decision boundary separates the data perfectly, the logistic regression model's confidence in it is unbounded. In BLR, this unbounded confidence is counteracted by the prior, which equips the posterior with tails even in directions $\theta_{\ast}$ in which the likelihood increases. In particular, if the prior is polynomially tailed (e.g.~a multivariate $t$-distribution), then the posterior has the same polynomial tails as the prior in every direction corresponding to a strictly separating hyperplane, and decays at least exponentially fast in almost all other directions.

In such a setting, the geometry of the posterior depends on \textit{how easily} the data set can be separated: If the two classes are well separated in space, a wide range of hyperplanes strictly separates them, and the posterior is heavy-tailed in a correspondingly large fraction of directions $\theta \in \sph^{d-1}$. Conversely, if the two classes can barely be separated, only few hyperplanes do so, and the posterior is heavy-tailed only in a small fraction of directions and light-tailed in all others. We run numerical experiments for both cases, using synthetic data sets of size $N = 1000$, which allow us to control how well the two classes are separated. As the prior, we employ the standard multivariate $t$-distribution $t_m(\fatzero, I_d)$ with $m = 3$ degrees of freedom, as in Section~\ref{SubSec:dim_indep_experiments}. This results in a log target density of the form
\begin{equation}
	\log(p(x))
	= -\frac{d+m}{2} \log(1 + \frac{1}{m} \norm{x}^2) -\sum_{n=1}^N \log\!\big(1 + \exp\!\big(- \ell^{(n)} \langle f^{(n)}, x\rangle\big)\big)
	\label{Eq:ht_BLR_target}
\end{equation}
for $x \in \R^d$, where we set $d := 25$ for both data sets. For more details, see Appendix \ref{SubApp:ht_BLR_targets}.

We compute the same performance metrics and run the same four samplers as in the BCLR experiment, except that PATT-GPSS now uses stepping-out in its radius update to account for the heavy tails.

\begin{table*}
	\caption{Performance metrics for the numerical experiment on the heavy-tailed BLR target \eqref{Eq:ht_BLR_target} for the data set with well-separated classes.}
	\label{Tab:ht_BLR_v1}
	\begin{tabular}{@{}lrrrrr@{}}
		\hline
		Sampler		& TDE/it	& Samples/s	& IAT		& TDE/ES	& ES/s \\
		\hline
		PATT-GPSS 	&  8.03		& 13080		&   24.13 	&  193.85 	& 542 \\
		PATT-SSS  	&  3.76		& 18871		&   54.18	&  203.83	& 348 \\
		PATT-HRUSS	&  5.02		& 20281		& 1206.79	& 6057.58	&  16 \\
		Stan's NUTS & 36.61		&  6930		&   23.21	&  849.63	& 298 \\
		\hline
	\end{tabular}
\end{table*}

\begin{table*}
	\caption{Performance metrics for the numerical experiment on the heavy-tailed BLR target \eqref{Eq:ht_BLR_target} for the data set with barely separable classes.}
	\label{Tab:ht_BLR_v2}
	\begin{tabular}{@{}lrrrrr@{}}
		\hline
		Sampler		& TDE/it	& Samples/s	& Mean IAT	& TDE/ES	& ES/s \\
		\hline
		PATT-GPSS 	&  9.79		& 10895		&   49.65 	&  485.89 	& 219 \\
		PATT-SSS  	&  5.13		& 14910		&  257.91	& 1324.34	&  58 \\
		PATT-HRUSS	&  4.94		& 20363		& 1422.25	& 7029.39	&  14 \\
		Stan's NUTS & 32.37		&  8316		&   23.13	&  748.91	& 359 \\
		\hline
	\end{tabular}
\end{table*}

The results are shown in Tables \ref{Tab:ht_BLR_v1} and \ref{Tab:ht_BLR_v2}. Appendix~\ref{SubApp:ht_BLR_plots} additionally shows the samplers' step size distributions, as well as their estimates of the target covariance and, where appropriate, correlation matrices. Compared to the results of the BCLR experiment, all four samplers perform markedly worse for the heavy-tailed BLR targets. Nevertheless, PATT-GPSS achieves the lowest TDE/ES of the four samplers for both targets, and the highest ES/s for the first one.

Let us examine the performance of PATT-GPSS in a bit more detail. In the first heavy-tailed BLR experiment, PATT-GPSS requires about twice as many target density evaluations per iteration as for the BCLR target\footnote{Note that this is in part because the BCLR experiment ran GPSS without stepping-out.} ($8.03$ versus $3.97$), and its IAT increases by an order of magnitude, from $2.13$ to $24.13$. Theorem~\ref{Thm:GPSS_gap_ht} does not apply here, since the target is heavy-tailed only in the directions of separating hyperplanes and light-tailed in all others. PATT-GPSS performs considerably worse for this target than GPSS does for the rotationally invariant $t$-distribution of comparable dimension in Section~\ref{SubSec:dim_indep_experiments} (TDE/ES of about $204$ versus $6$, cf.~Figure~\ref{Fig:dim_indep_experiments}). Thus, the performance of GPSS may deteriorate when moving from the idealized heavy-tailed setting of Theorem \ref{Thm:GPSS_gap_ht} to more realistic ones.

In the second heavy-tailed BLR experiment, PATT-GPSS requires about as many target density evaluations per iteration as in the first, but its sample quality is considerably lower (the IAT roughly doubles), even though the target's dimension remains the same. A possible explanation is the following: Under the BLR model, parameters $x \in \R^d$ that strictly separate the data (and whose norm is plausible under the prior) have much higher posterior density than those that misclassify some data points. Since only few hyperplanes separate the two classes here, the corresponding unit normal vectors $\theta_{\ast} \in \sph^{d-1}$ make up only a small fraction of all directions. Consequently, the target is strongly `directionally concentrated', and the affine transformations of PATT cannot substantially reduce this concentration. The direction update of GPSS within PATT-GPSS, which relies on geodesic slice sampling, therefore has to sample from a distribution on $\sph^{d-1}$ that is concentrated on a small region. For such a strongly concentrated distribution, the curvature and boundedness of the sphere are largely irrelevant. In particular, with increasing concentration, the performance of the auxiliary transition on $\sph^{d-1}$ approaches that of HRUSS for an analogous target on $\R^{d-1}$, which in turn deteriorates with increasing dimension $d$ (cf.~Figure~\ref{Fig:dim_indep_experiments}). For the general case, we conclude that if the target distribution is strongly directionally concentrated, this can cause the GPSS direction update to become the performance bottleneck of PATT-GPSS.

\section{Discussion} \label{Sec:discussion}

For rotationally invariant targets, GPSS has a dimension-independent spectral gap, both in the light-tailed setting of Theorem~\ref{Thm:GPSS_gap_lt} and in the heavy-tailed setting of Theorem~\ref{Thm:GPSS_gap_ht}. In the experiments of Section~\ref{SubSec:dim_indep_experiments}, the TDE/ES of GPSS remains roughly constant across all tested dimensions, whereas that of HRUSS grows at least linearly with $d$. Beyond rotational invariance, PATT-GPSS achieves the lowest TDE/ES among the samplers considered on the heavy-tailed BLR targets, but its efficiency drops considerably for barely separable data, presumably due to the strong directional concentration of the posterior.

These findings raise several questions for future work. First, our theory does not quantify how well GPSS performs for targets that are not rotationally invariant, for instance if they are not even centered at the origin. In particular, spectral gap bounds that remain stable under perturbations of rotational invariance would be desirable. Such bounds could explain why PATT-GPSS performs well on the BCLR target, for which the transformed target is only approximately rotationally invariant.

Second, the constants in Theorems~\ref{Thm:GPSS_gap_lt} and \ref{Thm:GPSS_gap_ht} may not be sharp. For instance, the bound $\gap_{\nu}(H) \geq 1/16$ guarantees an integrated autocorrelation time of at most $31$ for every non-constant $f \in \mathsf{L}^2(\nu)$, whereas the mean IAT of GPSS in Section~\ref{SubSec:dim_indep_experiments}, which only concerns coordinate functions, is about $1$ in all tested dimensions (not shown in Figure~\ref{Fig:dim_indep_experiments}).

Third, the second heavy-tailed BLR experiment suggests that a strong directional concentration of the target turns the direction update of GPSS into a performance bottleneck. In this case, the performance of the direction update may be similar to that of an analogous HRUSS instance, so that the bottleneck presumably becomes more severe with increasing dimension. It remains open whether modifications of the direction update, for instance a non-uniform choice of the geodesic, can remove this bottleneck, and whether PATT can be complemented by transformations that reduce directional concentration.

Finally, PATT-SSS performs best of all samplers on the BCLR target, and on par with PATT-GPSS for the BLR target with well-separated data, but deteriorates more strongly for the BLR target with barely separable data. Since SSS also relies on geodesic slice sampling on the sphere, it would be interesting to see whether our techniques can be adapted to SSS, complementing the recent mixing time bounds of \cite{Milinanni_stereo_mixing} for the stereographic projection sampler.


Overall, GPSS offers provable dimension-independence for rotationally invariant light- and heavy-tailed targets and, within PATT, competitive performance in more realistic settings.

\begin{appendix}
\section{Proofs of Technical Lemmas} \label{App:proofs_tech_lems}

Since both GPSS and its corresponding ISS variant PSS are fundamentally based on the polar coordinates formula, cf.~\cite[Theorem~15.13]{Schilling}, we state it for convenience of the reader.

\begin{proposition} \label{Prop:polar_coords}
	For any Lebesgue-integrable function $f \colon \R^d \ra \R$ one has
	\begin{equation*}
		\int_{\R^d} f(x) \d x
		= \int_{\sph^{d-1}} \int_0^{\infty} f(r \theta) r^{d-1} \d r \, \sigma_{d-1}(\d \theta) ,
	\end{equation*}
	where $\sigma_{d-1}$ denotes the canonical volume measure on $(\sph^{d-1},\B(\sph^{d-1}))$ with total mass $\sphsurf_{d-1} := \sigma_{d-1}(\sph^{d-1})$. Moreover, in terms of the uniform distribution on the sphere, which for $A\in\B(\sph^{d-1})$ is given by $\U_{\sph^{d-1}}(A) = \sigma_{d-1}(A)/\sphsurf_{d-1}$, it reads as
	\begin{equation*}
		\int_{\R^d} f(x) \d x
		= \sphsurf_{d-1} \int_{\sph^{d-1}} \int_0^{\infty} f(r \theta) r^{d-1} \d r \, \U_{\sph^{d-1}}(\d \theta) .
	\end{equation*}
\end{proposition}

In the following, we prove Lemmas~\ref{Lem:simplified_slice}, \ref{Lem:OS_reversibility}, \ref{Lem:GPSS_OS_to_GRW} and \ref{Lem:GRW_positive}. The latter two results also appear in \citet[Lemmas~4.17 and 4.18]{PhilipDiss}, but we include their proofs to keep the paper self-contained.

\begin{proof}[Proof of Lemma \ref{Lem:simplified_slice}]
	For the (light-tailed) setting of Theorem~\ref{Thm:GPSS_gap_lt}, the claim follows by \cite[Lemma~3.15]{PSS_gap}. Hence for the remainder of the proof we assume to be in the (heavy-tailed) setting of Theorem~\ref{Thm:GPSS_gap_ht}.

	We begin by showing that the twice differentiable auxiliary function
	\begin{equation}
		h_1 \colon \coint{0}{\infty} \ra \coint{0}{\infty} , \quad r \mapsto r^{d-1} \psi(r)^{-(d+m)}
		\label{Eq:aux_fct_h_1}
	\end{equation}
	is unimodal with maximum at some $\rmode \in \ooint{0}{\infty}$ and that it vanishes at both boundaries of its domain. We prove that the restrictions of $h_1$ to $\ocint{0}{\rmode}$ and $\coint{\rmode}{\infty}$, denoted as $h_1|_{\ocint{0}{\rmode}}$, $h_1|_{\coint{\rmode}{\infty}}$, are strictly increasing and strictly decreasing, respectively, with
	\begin{equation*}
		h_1(0)
		= 0
		= \lim_{r \ra \infty} h_1(r) .
	\end{equation*}
	In particular, both of these restrictions map their domain bijectively onto $\ocint{0}{h_1(\rmode)}$.

	Thanks to our assumptions on $\psi$ (cf.~Theorem \ref{Thm:GPSS_gap_ht}), we can argue with derivatives. We begin by computing the derivative of $h_1$, that is,
	\begin{align*}
		h_1^{\prime}(r)
		&= (d-1) r^{d-2} \psi(r)^{-(d+m)} - (d+m) r^{d-1} \psi^{\prime}(r) \psi(r)^{-(d+m+1)} \\
		&= \big( (d-1) \psi(r) - (d+m) r \psi^{\prime}(r) \big) r^{d-2} \psi(r)^{-(d+m+1)} .
	\end{align*}
	Next, we isolate the first factor into the auxiliary function
	\begin{equation*}
		h_2 \colon \coint{0}{\infty} \ra \R, \quad
		r \mapsto (d-1) \psi(r) - (d+m) r \psi^{\prime}(r)
	\end{equation*}
	and again differentiate, obtaining
	\begin{align*}
		h_2^{\prime}(r)
		&= (d-1) \psi^{\prime}(r) - (d+m) \big( \psi^{\prime}(r) + r \psi^{\prime\prime}(r) \big) \\
		&= -(m+1) \psi^{\prime}(r) - (d+m) r \psi^{\prime\prime}(r) .
	\end{align*}
	Since we assumed $\psi$ to be strictly increasing and convex, we know that $\psi^{\prime} > 0$ at least on $\ooint{0}{\infty}$ and $\psi^{\prime\prime} \geq 0$ everywhere. Plugging this into the above representation yields $h_2^{\prime} < 0$ on $\ooint{0}{\infty}$, so $h_2$ must be strictly decreasing. We also have $h_2(0) = (d-1) \psi(0) > 0$. Furthermore, $\psi^{\prime\prime} \geq 0$ implies that $\psi^{\prime}$ is non-decreasing, so $\psi^{\prime}(r) \geq \psi^{\prime}(1) > 0$ for $r \geq 1$. As a consequence, we obtain the uniform bound
	\begin{equation*}
		h_2^{\prime}(r)
		\leq -(m+1) \psi^{\prime}(1) 
		< 0 ,
		\qquad r \in \coint{1}{\infty} ,
	\end{equation*}
	which immediately yields $\lim_{r \ra \infty} h_2(r) = -\infty$. Combining our observations on $h_2$, we see that the function starts out at a positive value $h_2(0) > 0$ and decreases towards $-\infty$ in a continuous, strictly monotone fashion. Hence, by the intermediate value theorem, there must be an $\rmode \in \ooint{0}{\infty}$ at which $h_2(\rmode) = 0$. With this $\rmode$, we get
	\begin{equation*}
		h_1^{\prime}(r)
		= \underbrace{h_2(r)}_{> 0} \underbrace{r^{d-2}}_{> 0} \underbrace{\psi(r)^{-(d+m+1)}}_{> 0}
		> 0
	\end{equation*}
	for $r \in \ooint{0}{\rmode}$ and
	\begin{equation*}
		h_1^{\prime}(r)
		= \underbrace{h_2(r)}_{< 0} \underbrace{r^{d-2}}_{> 0} \underbrace{\psi(r)^{-(d+m+1)}}_{> 0}
		< 0
	\end{equation*}
	for $r \in \ooint{\rmode}{\infty}$. Hence $h_1$ is strictly increasing on $\ocint{0}{\rmode}$ and strictly decreasing on $\coint{\rmode}{\infty}$.

	It remains to verify the claims regarding the behavior of $h_1$ at the boundaries of its domain, as well as the bijectivity of the restrictions. The identity $h_1(0) = 0$ is trivial. For the behavior at the right boundary, we note that the assumptions on $\psi$ ensure $\lim_{r \ra \infty} \psi(r) = \infty$, which allows us to bound this limit of $h_1$ by iteratively applying L'H\^opital's rule and the bound $\psi^{\prime}(r) \geq \psi^{\prime}(1)$ noted earlier, for a total of $d-1$ times. That is, we write
	\begin{align*}
		\lim_{r \ra \infty} h_1(r)
		= \lim_{r \ra \infty} \frac{r^{d-1}}{\psi(r)^{d+m}} 
		&= \lim_{r \ra \infty} \frac{(d-1) r^{d-2}}{(d+m) \psi^{\prime}(r) \psi(r)^{d+m-1}} \\ 
		&\leq \frac{d-1}{(d+m) \psi^{\prime}(1)} \lim_{r \ra \infty} \frac{r^{d-2}}{\psi(r)^{d+m-1}} \\ 
		&\leq \ldots 
		\leq \frac{(d-1)!}{(d+m)! / (m+1)! \, \psi^{\prime}(1)^{d-1}} \lim_{r \ra \infty} \frac{1}{\psi(r)^{m+1}} 
		= 0 , 
	\end{align*}
	which by $h_1 \geq 0$ yields $\lim_{r \ra \infty} h_1(r) = 0$.
	By our above analysis and the continuity of $h_1$, each of the restrictions $h_1|_{\ocint{0}{\rmode}}$ and $h_1|_{\coint{\rmode}{\infty}}$ has the image $\ocint{0}{h_1(\rmode)}$. Moreover, by their strict monotonicity, the restrictions are also injective. Hence, both map their respective domain bijectively onto $\ocint{0}{h_1(\rmode)}$.

	Finally, we observe that
	\begin{equation*}
		\varrho(x)
		= Z(p)(x) 
		= \norm{x}^{d-1} p(x) 
		= \norm{x}^{d-1} \psi(\norm{x})^{-(d+m)} 
		= h_1(\norm{x}) 
	\end{equation*}
	and conclude that, for any $t \in \ooint{0}{h_1(\rmode)}$, one has
	\begin{align*}
		L(\varrho, t)
		&= \{ x \in \R^d \colon h_1(\norm{x}) > t \} 
		= \big\{ x \in \R^d \colon h_1|_{\ocint{0}{\rmode}}^{-1}(t) < \norm{x} < h_1|_{\coint{\rmode}{\infty}}^{-1}(t) \big\} . 
	\end{align*}
	By defining $r_{\min} := h_1|_{\ocint{0}{\rmode}}^{-1}$ as well as $r_{\max} := h_1|_{\coint{\rmode}{\infty}}^{-1}$ and noting that $\sup \varrho = h_1(\rmode)$ (by our analysis above), we obtain precisely the formula for $L(\varrho,t)$ claimed by the lemma, which concludes the proof.
\end{proof}

As a direct consequence of Lemma \ref{Lem:simplified_slice} and the polar coordinates formula, the normalized reference measure $\zeta_t$ on the level sets factorizes in polar coordinates.

\begin{corollary} \label{Cor:zeta_t_product}
	Let the assumptions either of Theorem~\ref{Thm:GPSS_gap_lt} or Theorem~\ref{Thm:GPSS_gap_ht} be satisfied and let $t \in \ooint{0}{\sup \varrho}$. Then $\zeta(L(\varrho,t)) = \lambda_1(\mathsf{I}(t)) \, \sphsurf_{d-1}$ and
	\begin{equation}
		\int_{L(\varrho,t)} f(x) \, \zeta_t(\d x)
		= \int_{\sph^{d-1}} \int_{\mathsf{I}(t)} f(r \theta) \, \U_{\mathsf{I}(t)}(\d r) \, \U_{\sph^{d-1}}(\d \theta)
		\label{Eq:zeta_t_product}
	\end{equation}
	for any $\zeta_t$-integrable $f \colon L(\varrho,t) \ra \R$. 
\end{corollary}
\begin{proof}
	By Lemma \ref{Lem:simplified_slice}, for any $r > 0$ and $\theta \in \sph^{d-1}$, we have $r\theta \in L(\varrho,t)$ if and only if $r \in \mathsf{I}(t)$. Applying Proposition \ref{Prop:polar_coords} to $x \mapsto \ind_{L(\varrho,t)}(x) f(x) \norm{x}^{1-d}$ gives
	\begin{equation*}
		\int_{L(\varrho,t)} f(x) \, \zeta(\d x)
		= \sphsurf_{d-1} \int_{\sph^{d-1}} \int_{\mathsf{I}(t)} f(r \theta) \d r \, \U_{\sph^{d-1}}(\d \theta) .
	\end{equation*}
	For $f \equiv 1$ this yields $\zeta(L(\varrho,t)) = \lambda_1(\mathsf{I}(t)) \, \sphsurf_{d-1}$, and dividing the general identity by this quantity yields \eqref{Eq:zeta_t_product}.
\end{proof}

\begin{proof}[Proof of Lemma \ref{Lem:OS_reversibility}]
	Recall that the GRW kernel $Q$ given by \eqref{Eq:GRW_kernel} is reversible w.r.t.~$\U_{\sph^{d-1}}$, see \cite[Proposition~15]{GSSS}. To notationally simplify the following computation, we set, for any $A \in \B(\R^d)$ and $r > 0$,
	\begin{equation*}
		A(r) := \{\theta \in \sph^{d-1} \colon r \theta \in A\}
		\subseteq \sph^{d-1} .
	\end{equation*}
	By \eqref{Eq:GPSS_OS_kernel_for_rot_inv} we have $H_t(r\theta, B) = \int_{\mathsf{I}(t)} Q(\theta, B(\tilde{r})) \, \U_{\mathsf{I}(t)}(\d \tilde{r})$ for $r \in \mathsf{I}(t)$, $\theta \in \sph^{d-1}$ and ${B \in \B(\R^d)}$. Applying \eqref{Eq:zeta_t_product}, Fubini's theorem and the reversibility of $Q$, we obtain
	\begin{align*}
		\int_A H_t(x, B) \, \zeta_t(\d x)
		&= \int_{\sph^{d-1}} \int_{\mathsf{I}(t)} \ind_A(r \theta) H_t(r \theta, B) \, \U_{\mathsf{I}(t)}(\d r) \, \U_{\sph^{d-1}}(\d \theta) \\ 
		&= \int_{\mathsf{I}(t)} \int_{\mathsf{I}(t)} \int_{A(r)} Q(\theta, B(\tilde{r})) \, \U_{\sph^{d-1}}(\d \theta) \, \U_{\mathsf{I}(t)}(\d \tilde{r}) \, \U_{\mathsf{I}(t)}(\d r) \\ 
		&= \int_{\mathsf{I}(t)} \int_{\mathsf{I}(t)} \int_{B(\tilde{r})} Q(\theta, A(r)) \, \U_{\sph^{d-1}}(\d \theta) \, \U_{\mathsf{I}(t)}(\d \tilde{r}) \, \U_{\mathsf{I}(t)}(\d r) \\ 
		&= \int_{\sph^{d-1}} \int_{\mathsf{I}(t)} \ind_B(\tilde{r} \theta) H_t(\tilde{r}\theta, A) \, \U_{\mathsf{I}(t)}(\d \tilde{r}) \, \U_{\sph^{d-1}}(\d \theta) 
		= \int_B H_t(x, A) \, \zeta_t(\d x) 
	\end{align*}
	for any $A, B \in \B(\R^d)$, which proves that $H_t$ is reversible w.r.t.~$\zeta_t$.
\end{proof}

For the proofs of Lemma \ref{Lem:GPSS_OS_to_GRW} and Lemma \ref{Lem:GRW_positive}, we require two additional well-known facts. For this, as in Section \ref{SubSec:spectral_gap}, let $(F,\F,\pi)$ be a probability space and $P$ a transition kernel on $F \times \F$ that is reversible w.r.t.~$\pi$. Then, as already mentioned there, the Markov operator ${\mathrm{P} \colon \mathsf{L}^2(\pi) \ra \mathsf{L}^2(\pi)}$ is self-adjoint (see e.g.~\citealp[Lemma~3.9]{DanielDiss}), meaning
\begin{equation*}
	\langle \mathrm{P} f, g \rangle_{\pi}
	= \langle f, \mathrm{P} g \rangle_{\pi} ,
	\qquad f,g \in \mathsf{L}^2(\pi) .
\end{equation*}
As a consequence of this self-adjointness, the operator norm allows the representation (see e.g.~\citealp[Theorem~V.5.7]{Werner})
\begin{equation}
	\norm{\mathrm{P}}_{\mathsf{L}^2_0(\pi) \ra \mathsf{L}^2_0(\pi)}
	= \sup_{f \in \mathsf{L}^2_0(\pi), \norm{f}_{\pi} \leq 1} \abs{\langle \mathrm{P} f, f \rangle_{\pi}} .
	\label{Eq:op_norm_via_inner_prod}
\end{equation}
Now we turn to the proof of Lemma \ref{Lem:GPSS_OS_to_GRW}.

\begin{proof}[Proof of Lemma \ref{Lem:GPSS_OS_to_GRW}]
	First, recall that by Corollary \ref{Cor:zeta_t_product} formula \eqref{Eq:zeta_t_product} holds for any $f \in \mathsf{L}^2(\zeta_t)$, since $\mathsf{L}^2(\zeta_t) \subseteq \mathsf{L}^1(\zeta_t)$.
	Additionally observe
	\begin{equation*}
		\mathrm{H}_t f (r \theta)
		= \int_{\sph^{d-1}} \URproj f (\tilde{\theta}) Q(\theta, \d \tilde{\theta}) 
		= \mathrm{Q} \, \URproj f (\theta)
	\end{equation*}
	for any $f \in \mathsf{L}^2(\zeta_t)$, $r \in \mathsf{I}(t)$ and $\theta \in \sph^{d-1}$. Then \eqref{Eq:GPSS_OS_inner_product_identity} follows, since for any $f_1, f_2 \in \mathsf{L}^2(\zeta_t)$ we have
	\begin{align*}
		\langle \mathrm{H}_t f_1, f_2 \rangle_{\zeta_t}
		\stackrel{\eqref{Eq:zeta_t_product}}{=} &\int_{\sph^{d-1}} \int_{\mathsf{I}(t)} \mathrm{H}_t f_1(r \theta) f_2(r \theta) \, \U_{\mathsf{I}(t)}(\d r) \, \U_{\sph^{d-1}}(\d \theta) \\ 
		= &\int_{\sph^{d-1}} \mathrm{Q} \, \URproj f_1 (\theta) \int_{\mathsf{I}(t)} f_2(r \theta) \, \U_{\mathsf{I}(t)}(\d r) \, \U_{\sph^{d-1}}(\d \theta) \\ 
		= &\int_{\sph^{d-1}} \mathrm{Q} \, \URproj f_1 (\theta) \URproj f_2(\theta) \U_{\sph^{d-1}}(\d \theta) 
		= \;\langle \mathrm{Q} \, \URproj f_1, \URproj f_2 \rangle_{\U_{\sph^{d-1}}} . 
	\end{align*}
	Regarding the inequality \eqref{Eq:gap_inequality_OS_to_GRW}, we first note that any $f \in \mathsf{L}^2_0(\zeta_t)$ satisfies
	\begin{equation*}
		\int_{\sph^{d-1}} \URproj f (\theta) \U_{\sph^{d-1}}(\d \theta)
		= \int_{\sph^{d-1}} \int_{\mathsf{I}(t)} f(r \theta) \, \U_{\mathsf{I}(t)}(\d r) \, \U_{\sph^{d-1}}(\d \theta) 
		\stackrel{\eqref{Eq:zeta_t_product}}{=} \int_{L(\varrho,t)} f(x) \zeta_t(\d x) 
		= 0 . 
	\end{equation*}
	Furthermore, by Jensen's inequality, one also has
	\begin{align*}
		\norm{\URproj f}_{\U_{\sph^{d-1}}}^2
		&= \int_{\sph^{d-1}} \bigg( \int_{\mathsf{I}(t)} f(r \theta) \, \U_{\mathsf{I}(t)}(\d r) \bigg)^{\!\!2} \; \U_{\sph^{d-1}}(\d \theta) \\ 
		&\leq \int_{\sph^{d-1}} \int_{\mathsf{I}(t)} f(r \theta)^2 \, \U_{\mathsf{I}(t)}(\d r) \, \U_{\sph^{d-1}}(\d \theta) 
		\stackrel{\eqref{Eq:zeta_t_product}}{=} \norm{f}_{\zeta_t}^2 
		< \infty 
	\end{align*}
	for any $f \in \mathsf{L}^2(\zeta_t)$. Together, these two observations yield
	\begin{equation}
		\{\URproj f \colon f \in \mathsf{L}^2_0(\zeta_t), \norm{f}_{\zeta_t} \leq 1\}
		\subseteq \{g \in \mathsf{L}^2_0(\U_{\sph^{d-1}}) \colon \norm{g}_{\U_{\sph^{d-1}}} \leq 1\} .
		\label{Eq:GPSS_fct_space_inclusion}
	\end{equation}
	Recall that $H_t$ is reversible w.r.t.~$\zeta_t$ by Lemma \ref{Lem:OS_reversibility}. Moreover, since $Q$ is merely a special case of geodesic slice sampling on the sphere, it is $\U_{\sph^{d-1}}$-reversible by \cite[Proposition~15]{GSSS}. Hence the Markov operators $\mathrm{H}_t$ and $\mathrm{Q}$ induced by the two kernels are self-adjoint and we can use \eqref{Eq:op_norm_via_inner_prod}. Combining this with the already proven identity \eqref{Eq:GPSS_OS_inner_product_identity} and the inclusion \eqref{Eq:GPSS_fct_space_inclusion}, we get
	\begin{align*}
		\norm{\mathrm{H}_t}_{\mathsf{L}^2_0(\zeta_t) \ra \mathsf{L}^2_0(\zeta_t)}
		\stackrel{\eqref{Eq:op_norm_via_inner_prod}}{=}
		&\sup_{f \in \mathsf{L}^2_0(\zeta_t), \norm{f}_{\zeta_t} \leq 1} \abs{ \langle \mathrm{H}_t f, f \rangle_{\zeta_t} } 
		\stackrel{\eqref{Eq:GPSS_OS_inner_product_identity}}{=}
		\sup_{f \in \mathsf{L}^2_0(\zeta_t), \norm{f}_{\zeta_t} \leq 1} \abs{ \langle \mathrm{Q} \, \URproj f, \URproj f \rangle_{\U_{\sph^{d-1}}} } \\ 
		\stackrel{\eqref{Eq:GPSS_fct_space_inclusion}}{\leq}
		&\sup_{g \in \mathsf{L}^2_0(\U_{\sph^{d-1}}), \norm{g}_{\U_{\sph^{d-1}}} \leq 1} \abs{ \langle \mathrm{Q} g, g \rangle_{\U_{\sph^{d-1}}} } 
		\stackrel{\eqref{Eq:op_norm_via_inner_prod}}{=} \norm{\mathrm{Q}}_{\mathsf{L}^2_0(\U_{\sph^{d-1}}) \ra \mathsf{L}^2_0(\U_{\sph^{d-1}})} 
	\end{align*}
	and thus
	\begin{equation*}
		\gap_{\zeta_t \!}(H_t)
		= 1 - \norm{\mathrm{H}_t}_{\mathsf{L}^2_0(\zeta_t) \ra \mathsf{L}^2_0(\zeta_t)} 
		\geq 1 - \norm{\mathrm{Q}}_{\mathsf{L}^2_0(\U_{\sph^{d-1}}) \ra \mathsf{L}^2_0(\U_{\sph^{d-1}})}
		= \gap_{\U_{\sph^{d-1}} \!\!}(Q) .
		\qedhere 
	\end{equation*}
\end{proof}

\begin{proof}[Proof of Lemma \ref{Lem:GRW_positive}]
	We begin by establishing various helpful representations and results. These rely on several auxiliary operators, all of which involve the set
	\begin{equation*}
		\S 
		:= \bigsqcup_{\theta \in \sph^{d-1}} \{\theta\} \times \sph^{d-2}_{\theta} .
	\end{equation*}
	To frame the domains and codomains of the aforementioned operators as $\mathsf{L}^2$-spaces, we define a probability measure $\bar{\mu}$ on $(\S,\B(\S))$ by
	\begin{equation*}
		\bar{\mu}(A)
		:= \int_{\sph^{d-1}} \int_{\sph^{d-2}_{\theta}} \ind_A(\theta, \tau) \, \U_{\sph^{d-2}_{\theta}}(\d \tau) \, \U_{\sph^{d-1}}(\d \theta) ,
		\qquad A \in \B(\S) .
	\end{equation*}
	Additionally, we introduce a family of functions $(T_{\omega})_{\omega \in \R}$ with $T_{\omega} \colon \S\to \S$. For this, observe that for any $(\theta, \tau) \in \S$ and $\omega \in \R$,
	\begin{equation*}
		\langle \gamma_{\theta,\tau}(\omega), \gamma_{-\tau,\theta}(\omega) \rangle
		= 0 ,
	\end{equation*}
	which shows that $\gamma_{-\tau,\theta}(\omega)$ lies in the great subsphere of $\sph^{d-1}$ w.r.t.~$\gamma_{\theta,\tau}(\omega)$. Thus
	\begin{equation*}
		T_{\omega}(\theta, \tau)
		:= (\gamma_{\theta,\tau}(\omega), \gamma_{-\tau,\theta}(\omega)) 
		= \big(\! \cos(\omega) \theta + \sin(\omega) \tau, \; \sin(\omega) \theta - \cos(\omega) \tau \big)
	\end{equation*}
	indeed maps $\S \ra \S$.
	Next, we specify the linear operators $V \colon \mathsf{L}^2(\U_{\sph^{d-1}}) \ra \mathsf{L}^2(\bar{\mu})$ and $V^{\ast} \colon \mathsf{L}^2(\bar{\mu}) \ra \mathsf{L}^2(\U_{\sph^{d-1}})$ as well as $W \colon \mathsf{L}^2(\bar{\mu}) \ra \mathsf{L}^2(\bar{\mu})$ by
	\begin{align*}
		V f (\theta, \tau)
		&:= f(\theta), \qquad 
		V^{\ast} \bar{f} (\theta)
		:= \int_{\sph^{d-2}_{\theta}} \bar{f}(\theta, \tilde{\tau}) \, \U_{\sph^{d-2}_{\theta}}(\d \tilde{\tau}) , \\
		W \bar{f} (\theta, \tau)
		&:= \int_0^{2 \uppi} \bar{f}(T_{\omega}(\theta, \tau)) \, \U_{\coint{0}{2 \uppi}}(\d \omega)
	\end{align*}
	for $f \in \mathsf{L}^2(\U_{\sph^{d-1}})$, $\bar{f} \in \mathsf{L}^2(\bar{\mu})$ and $(\theta, \tau) \in \S$.
	Next, we establish a series of auxiliary statements that, suitably combined, imply our desired result:
	\begin{longlist}
		\item\label{Enum:Q_formula} The Markov operator $\mathrm{Q} \colon \mathsf{L}^2(\U_{\sph^{d-1}}) \ra \mathsf{L}^2(\U_{\sph^{d-1}})$ induced by \eqref{Eq:GRW_kernel} satisfies ${\mathrm{Q} = V^{\ast} W V}$. \\
		\noindent\emph{Proof of \eqref{Enum:Q_formula}:}
		By the definitions of the operators, for any $f \in \mathsf{L}^2(\U_{\sph^{d-1}})$, $\theta \in \sph^{d-1}$ we get
		\begin{align*}
			V^{\ast} W V f (\theta)
			&= \int_{\sph^{d-2}_{\theta}} W V f (\theta, \tau) \, \U_{\sph^{d-2}_{\theta}}(\d \tau) \\ 
			&= \int_{\sph^{d-2}_{\theta}} \int_0^{2 \uppi} V f (T_{\omega}(\theta, \tau)) \, \U_{\coint{0}{2 \uppi}}(\d \omega) \, \U_{\sph^{d-2}_{\theta}}(\d \tau) \\ 
			&= \int_{\sph^{d-2}_{\theta}} \int_0^{2 \uppi} f (\gamma_{\theta,\tau}(\omega)) \, \U_{\coint{0}{2 \uppi}}(\d \omega) \, \U_{\sph^{d-2}_{\theta}}(\d \tau) 
			= \mathrm{Q} f (\theta). 
		\end{align*}
		\item\label{Enum:V_adj} For any $f \in \mathsf{L}^2(\U_{\sph^{d-1}})$, $\bar{f} \in \mathsf{L}^2(\bar{\mu})$ we have $\langle V f, \bar{f} \rangle_{\bar{\mu}} = \langle f, V^{\ast} \bar{f} \rangle_{\U_{\sph^{d-1}}}$, i.e., $V^{\ast}$ is the adjoint of $V$. \\
		\noindent\emph{Proof of \eqref{Enum:V_adj}:} The definitions of the operators yield
		\begin{align*}
			\langle V f, \bar{f} \rangle_{\bar{\mu}} 
			&= \int_{\sph^{d-1}} \int_{\sph^{d-2}_{\theta}} f(\theta) \bar{f}(\theta, \tau) \, \U_{\sph^{d-2}_{\theta}}(\d \tau) \, \U_{\sph^{d-1}}(\d \theta) \\ 
			&= \int_{\sph^{d-1}} f(\theta) V^{\ast} \bar{f}(\theta) \, \U_{\sph^{d-1}}(\d \theta) 
			= \langle f, V^{\ast} \bar{f} \rangle_{\U_{\sph^{d-1}}} . 
		\end{align*}
		\item\label{Enum:T_comp} For any $(\theta, \tau) \in \S$ and $\omega_1, \omega_2 \in \R$, we have	 $T_{\omega_1\!}(T_{\omega_2\!}(\theta, \tau)) = T_{\omega_1 - \omega_2\!}(\theta, -\tau)$. \\
		\noindent\emph{Proof of \eqref{Enum:T_comp}:} 
		This statement is easily verified by applying the definition of $T_{\omega}$ and the well-known angle addition and subtraction theorems
		\begin{align*}
			\sin(\omega_1) \cos(\omega_2) - \cos(\omega_1) \sin(\omega_2)
			&= \sin(\omega_1 - \omega_2) , \\
			\sin(\omega_1) \sin(\omega_2) + \cos(\omega_1) \cos(\omega_2)
			&= \cos(\omega_1 - \omega_2) .
		\end{align*}
		\item\label{Enum:W_identity} For any $f \in \mathsf{L}^2(\U_{\sph^{d-1}})$ and $(\theta, \tau) \in \S$, we have $W^2 V f (\theta, \tau) = W V f (\theta, \tau)$. \\
		\noindent\emph{Proof of \eqref{Enum:W_identity}:} First, by applying \eqref{Enum:T_comp} and the $2 \uppi$-periodicity of $T_{\omega}$ in $\omega$ we obtain
		\begin{align*}
			W \bar{f} (T_{\omega_2\!}(\theta, \tau))
			&= \int_0^{2 \uppi} \bar{f}(T_{\omega_1\!}(T_{\omega_2\!}(\theta, \tau))) \, \U_{\coint{0}{2 \uppi}}(\d \omega_1) 
			= \int_0^{2 \uppi} \bar{f}(T_{\omega_1 - \omega_2\!}(\theta, -\tau)) \, \U_{\coint{0}{2 \uppi}}(\d \omega_1) \\ 
			&= \int_0^{2 \uppi} \bar{f}(T_{\omega}(\theta, -\tau)) \, \U_{\coint{0}{2 \uppi}}(\d \omega) 
			= W \bar{f} (\theta, -\tau) 
		\end{align*}
		for any $\bar{f} \in \mathsf{L}^2(\bar{\mu})$, $\omega_2 \in \R$. This yields
		\begin{equation*}
			W^2 \bar{f} (\theta, \tau)
			= \int_0^{2 \uppi} W \bar{f} (T_{\omega}(\theta, \tau)) \, \U_{\coint{0}{2 \uppi}}(\d \omega) 
			= W \bar{f} (\theta, -\tau) . 
		\end{equation*}
		Next, we observe that the identities $\cos(\omega) = \cos(-\omega)$ and $-\sin(\omega) = \sin(-\omega)$ together give $\gamma_{\theta,-\tau}(\omega) = \gamma_{\theta,\tau}(-\omega)$. Combined with the $2\uppi$-periodicity of $\gamma_{\theta,\tau}$, we obtain
		\begin{align*}
			W V f (\theta, -\tau)
			&= \int_0^{2 \uppi} V f(T_{\omega}(\theta, -\tau)) \, \U_{\coint{0}{2 \uppi}}(\d \omega) 
			= \int_0^{2 \uppi} f(\gamma_{\theta,-\tau}(\omega)) \, \U_{\coint{0}{2 \uppi}}(\d \omega) \\ 
			&= \int_0^{2 \uppi} f(\gamma_{\theta,\tau}(-\omega)) \, \U_{\coint{0}{2 \uppi}}(\d \omega) 
			= \int_0^{2 \uppi} f(\gamma_{\theta,\tau}(\omega)) \, \U_{\coint{0}{2 \uppi}}(\d \omega) 
			= W V f (\theta, \tau) . 
		\end{align*}
		Combining the last two identities (by setting $\bar{f} := V f$ in the former), we get
		\begin{equation*}
			W^2 V f (\theta, \tau)
			= W V f (\theta, -\tau)
			= W V f (\theta, \tau) .		
		\end{equation*}
		\item\label{Enum:W_self-adj} The operator $W$ is self-adjoint, i.e. $\langle W \bar{f}_1, \bar{f}_2 \rangle_{\bar{\mu}} = \langle \bar{f}_1, W \bar{f}_2 \rangle_{\bar{\mu}}$ for any $\bar{f}_1, \bar{f}_2 \in \mathsf{L}^2(\bar{\mu})$. \\
		\noindent\emph{Proof of \eqref{Enum:W_self-adj}:} By \cite[Lemma~2]{GSSS}, one has
		\begin{equation*}
			\int_{\sph^{d-1}} \int_{\sph^{d-2}_{\theta}} \bar{f}(\theta, \tau) \, \U_{\sph^{d-2}_{\theta}}(\d \tau) \, \U_{\sph^{d-1}}(\d \theta)
			= \int_{\sph^{d-1}} \int_{\sph^{d-2}_{\theta}} \bar{f}(T_{\omega}(\theta, \tau)) \, \U_{\sph^{d-2}_{\theta}}(\d \tau) \, \U_{\sph^{d-1}}(\d \theta)
		\end{equation*}
		for any $\bar{f} \in \mathsf{L}^2(\bar{\mu})$ and $\omega \in \R$. Additionally, \eqref{Enum:T_comp} implies
		\begin{equation*}
			T_{\omega}(T_{\omega}(\theta, \tau))
			= T_0(\theta, -\tau)
			= (\theta, \tau) ,
			\qquad (\theta, \tau) \in \S, \omega \in \R .
		\end{equation*}	
		By these observations and Fubini's theorem, we get
		\begin{align*}
			&\langle W \bar{f}_1, \bar{f}_2 \rangle_{\bar{\mu}} 
			= \int_0^{2 \uppi} \int_{\sph^{d-1}} \int_{\sph^{d-2}_{\theta}} \bar{f}_1(T_{\omega}(\theta, \tau)) \bar{f}_2(\theta, \tau) \, \U_{\sph^{d-2}_{\theta}}(\d \tau) \, \U_{\sph^{d-1}}(\d \theta) \, \U_{\coint{0}{2 \uppi}}(\d \omega) \\ 
			&= \int_0^{2 \uppi} \int_{\sph^{d-1}} \int_{\sph^{d-2}_{\theta}} \bar{f}_1(T_{\omega}(T_{\omega}(\theta, \tau))) \bar{f}_2(T_{\omega}(\theta, \tau)) \, \U_{\sph^{d-2}_{\theta}}(\d \tau) \, \U_{\sph^{d-1}}(\d \theta) \, \U_{\coint{0}{2 \uppi}}(\d \omega) \\ 
			&= \int_0^{2 \uppi} \int_{\sph^{d-1}} \int_{\sph^{d-2}_{\theta}} \bar{f}_1(\theta, \tau) \bar{f}_2(T_{\omega}(\theta, \tau)) \, \U_{\sph^{d-2}_{\theta}}(\d \tau) \, \U_{\sph^{d-1}}(\d \theta) \, \U_{\coint{0}{2 \uppi}}(\d \omega) 
			= \langle \bar{f}_1, W \bar{f}_2 \rangle_{\bar{\mu}} . 
		\end{align*}
	\end{longlist}
	Having verified the auxiliary results \eqref{Enum:Q_formula}--\eqref{Enum:W_self-adj}, we may now conclude the proof of Lemma~\ref{Lem:GRW_positive} as follows: For any $f \in \mathsf{L}^2(\U_{\sph^{d-1}})$, we get
	\begin{align*}
		\langle \mathrm{Q} f, f \rangle_{\U_{\sph^{d-1}}}
		&\stackrel{\eqref{Enum:Q_formula}}{=} \langle V^{\ast} W V f, f \rangle_{\U_{\sph^{d-1}}}
		\stackrel{\eqref{Enum:V_adj}}{=} \langle W V f, V f \rangle_{\bar{\mu}}
		\stackrel{\eqref{Enum:W_identity}}{=} \langle W^2 V f, V f \rangle_{\bar{\mu}} \\
		&\stackrel{\eqref{Enum:W_self-adj}}{=} \langle W V f, W V f \rangle_{\bar{\mu}} 
		= \norm{W V f}_{\bar{\mu}}^2
		\geq 0,
	\end{align*}
	which verifies that $\mathrm{Q}$ is positive semi-definite.
\end{proof}

\section{Proof of Theorem \ref{Thm:PSS_gap_ht}} \label{App:PSS_gap_ht} 

The proof of Theorem \ref{Thm:PSS_gap_ht} is based on showing that the ISS kernel satisfies a Wasserstein contraction condition. We introduce the required objects and note that we consider the Wasserstein distance only w.r.t.~the Euclidean metric.

Let $G \subseteq \R^d$ and denote by $\mu_1$, $\mu_2$ two distributions on $(G,\B(G))$. Then the Wasserstein distance (w.r.t.~the Euclidean metric) between $\mu_1$ and $\mu_2$ is defined as
\begin{equation*}
	\W(\mu_1, \mu_2)
	:= \inf_{\alpha \in \mathcal{C}(\mu_1,\mu_2)} \int_{G \times G} \norm{x - y} \alpha(\d x \,\d y) ,
\end{equation*}
where $\mathcal{C}(\mu_1,\mu_2)$ denotes the set of all couplings between $\mu_1$ and $\mu_2$, i.e., of the distributions $\alpha$ on $(G \times G, \B(G \times G))$ with $\alpha(A \times G) = \mu_1(A)$ and $\alpha(G \times A) = \mu_2(A)$ for any $A \in \B(G)$.

Based on the Wasserstein distance, the Dobrushin coefficient $\Dob(P)$ of a transition kernel $P$ on $G \times \B(G)$ is defined as
\begin{equation*}
	\Dob(P)
	:= \sup_{x,y \in G, x \neq y} \frac{\W(P(x,\cdot),P(y,\cdot))}{\norm{x - y}}.
\end{equation*}
If the kernel $P$ satisfies $\Dob(P) < 1$, we call it \textit{Wasserstein contractive}. 

Our proof relies on the following well-known relation between the Dobrushin coefficient of a Markov kernel and the spectral gap of its induced linear operator, cf.~\cite[Proposition~30]{Ollivier} and the references therein.

\begin{proposition} \label{Prop:contraction_to_gap}
	Let $P$ be a transition kernel on $G \times \B(G)$ that is reversible w.r.t.~a distribution $\nu$ on $(G,\B(G))$. Assume $\nu$ has a finite second moment, in the sense that there is an $x_{\ast} \in G$ such that $\int_G \norm{x - x_{\ast}}^2 \, \nu(\d x) < \infty$. Then
	\begin{equation*}
		\gap_{\nu}(P)
		\geq 1 - \Dob(P) .
	\end{equation*}
\end{proposition}
\begin{proof}
	For $\Dob(P) \geq 1$, the inequality is trivial because $\gap_{\nu}(P) \geq 0$ by \eqref{Eq:gap_Dirichlet}. For $\Dob(P) < 1$, the result follows by \cite[Proposition~30]{Ollivier} with Ricci curvature $\kappa = 1 - \Dob(P)$, whose condition $\sigma < \infty$ follows from $\norm{y-z}^2 \leq 2 \norm{y - x_{\ast}}^2 + 2 \norm{z - x_{\ast}}^2$ and the stationarity of $\nu$, which give $\sigma^2 \leq 2\int_G \norm{y-x_{\ast}}^2\,\nu(\d y) < \infty$. 
\end{proof}

By the above inequality, an upper bound on the Dobrushin coefficient yields a lower bound on the spectral gap. To utilize this in our proof of Theorem \ref{Thm:PSS_gap_ht}, we establish the following Wasserstein contraction result regarding PSS for polynomially tailed targets in one dimension, cf. \cite[Theorem 2.8]{PhilipDiss} for a more general formulation. 

\begin{lemma} \label{Lem:PSS_contraction_ht}
	Let $G = \coint{0}{\infty}$, $m \in \ooint{1}{\infty}$ and $\psi \colon G \ra \ooint{0}{\infty}$ be continuously differentiable, strictly increasing and convex. Let $\nu$ be the distribution on $(G,\B(G))$ with density
	\begin{equation*}
		\varrho(r)
		= \psi(r)^{-(m+1)} ,
		\qquad r \in G .
	\end{equation*}
	Then the transition kernel $\I$ of PSS for $\varrho$ satisfies
	\begin{equation*}
		\Dob(\I)
		\leq \frac{m+1}{2m}.
	\end{equation*}
\end{lemma}
\begin{proof}
	From the assumptions on $\psi$, it follows that $\inf \varrho = 0$ and
	\begin{equation*}
		\sup \varrho = \varrho(0) = \psi(0)^{-(m+1)} .
	\end{equation*}
	Furthermore, it is easily seen that $\psi$ is bijective and that its inverse $\psi^{-1} \colon \coint{\psi(0)}{\infty} \ra \coint{0}{\infty}$ is also strictly increasing. Hence, for $t \in \ooint{0}{\sup \varrho}$ one gets
	\begin{align*}
		L(\varrho,t)
		&= \big\{r \in G \colon \psi(r) < t^{-1/(m+1)}\big\} \\
		&= \big\{r \in G \colon r < \psi^{-1}\big(t^{-1/(m+1)}\big)\big\}
		= \cointb{0}{\psi^{-1}\big(t^{-1/(m+1)}\big)} ,
	\end{align*}
	where the first equality relies on $t \mapsto t^{-1/(m+1)}$ being strictly decreasing and the second on $\psi^{-1}$ being strictly increasing.

	Since $G \subseteq \R$, the reference measure of PSS simplifies to $\zeta = \lambda_1$. Thus, for a given threshold $t$, the $X$-update draws the next state from
	\begin{equation*}
		\U_{L(\varrho,t)}
		= \U_{\coint{0}{\psi^{-1}(t^{-1/(m+1)})}} .
	\end{equation*}
	Substituting $t = \varrho(r) u_1$ and using $\varrho(r)^{-1/(m+1)} = \psi(r)$, we obtain the representation
	\begin{equation*}
		\I(r, A)
		= \int_0^1 \int_0^1 \ind_A\big(\psi^{-1}\big(\psi(r) u_1^{-1/(m+1)}\big) u_2\big) \, \d u_2 \, \d u_1 ,
		\qquad r \in G, \; A \in \B(G) .
	\end{equation*}
	For $r_1, r_2 \in G$, simulating both kernels with the same $(u_1, u_2) \in \ooint{0}{1}^2$ corresponds to the coupling $\alpha_{r_1,r_2} \in \mathcal{C}(\I(r_1,\cdot),\I(r_2,\cdot))$ determined by
	\begin{align*}
		\alpha_{r_1,r_2}(A_1 \times A_2)
		= \int_0^1 \int_0^1 &\ind_{A_1 \!}\big(\psi^{-1}\big(\psi(r_1) u_1^{-1/(m+1)}\big) u_2\big) \\
		&\ind_{A_2 \!}\big(\psi^{-1}\big(\psi(r_2) u_1^{-1/(m+1)}\big) u_2\big) \, \d u_2 \, \d u_1
	\end{align*}
	for $A_1, A_2 \in \B(G)$.

	Now we show that for any $v \in \coint{1}{\infty}$, the function
	\begin{equation*}
 		g_v \colon \coint{0}{\infty} \ra \coint{0}{\infty}, \quad r \mapsto \psi^{-1}(\psi(r) v)
	\end{equation*}
	is $v$-Lipschitz, that is,
	\begin{equation}
		\abs{g_v(r_1) - g_v(r_2)}
		\leq v \, \abs{r_1 - r_2} ,
		\qquad r_1, r_2 \in \coint{0}{\infty} .
		\label{Eq:Lipschitz_property}
	\end{equation}
	By the inverse function theorem, $\psi^{-1}$ is continuously differentiable with derivative
	\begin{equation*}
		(\psi^{-1})^{\prime}(s)
		= \psi^{\prime}(\psi^{-1}(s))^{-1} ,
		\qquad s \in \ooint{\psi(0)}{\infty} .
	\end{equation*}
	Since $\psi^{-1}$ is strictly increasing, $\psi > 0$ and $v \geq 1$, we have
	\begin{equation*}
		g_v(r)
		= \psi^{-1}(\psi(r) v)
		\geq \psi^{-1}(\psi(r))
		= r .
	\end{equation*}
	Moreover, by the convexity of $\psi$, its derivative $\psi^{\prime}$ must be non-decreasing. By the chain rule and all of these observations, we may compute and then bound the derivative of $g_v$ as
	\begin{equation*}
		g_v^{\prime}(r)
		= \psi^{\prime}(r) v \cdot (\psi^{-1})^{\prime}(\psi(r) v) 
		= \frac{\psi^{\prime}(r) v}{\psi^{\prime}(\psi^{-1}(\psi(r) v))} 
		= \frac{\psi^{\prime}(r) v}{\psi^{\prime}(g_v(r))} 
		\leq \frac{\psi^{\prime}(r) v}{\psi^{\prime}(r)} 
		= v . 
	\end{equation*}
	As $g_v$ is easily seen to be strictly increasing, so that $g_v^{\prime} \geq 0$, the above bound implies ${\abs{g_v^{\prime}(r)} \leq v}$, which is well-known to yield the claimed Lipschitz property \eqref{Eq:Lipschitz_property}.

	In addition to \eqref{Eq:Lipschitz_property}, note that
	\begin{equation}
		\int_0^1 u^{1/q} \d u
		= \frac{1}{1 + 1/q}
		= \frac{q}{q+1} ,
		\qquad q \in \R \setminus \ccint{-1}{0} .
		\label{Eq:elementary_integral}
	\end{equation}
	Using the previously stated considerations and the coupling, for any $r_1, r_2 \in G$ we obtain
	\begin{align*}
		&\; \W(\I(r_1,\cdot),\I(r_2,\cdot)) 
		\leq \int_{G \times G} \abs{\tilde{r}_1 - \tilde{r}_2} \, \alpha_{r_1,r_2}(\d \tilde{r}_1 \d \tilde{r}_2) \\ 
		&\;= \int_0^1 \int_0^1 \abs{ \psi^{-1}\big(\psi(r_1) u_1^{-1/(m+1)}\big) u_2 - \psi^{-1}\big(\psi(r_2) u_1^{-1/(m+1)}\big) u_2 } \d u_2 \, \d u_1 \\ 
		&\stackrel{\eqref{Eq:elementary_integral}}{=}\; \frac{1}{2} \int_0^1 \abs{ \psi^{-1}\big(\psi(r_1) u_1^{-1/(m+1)}\big) - \psi^{-1}\big(\psi(r_2) u_1^{-1/(m+1)}\big) } \d u_1 \\ 
		&\stackrel{\eqref{Eq:Lipschitz_property}}{\leq}\; \frac{1}{2} \int_0^1 \abs{r_1 - r_2} \, u_1^{-1/(m+1)} \d u_1 
		\stackrel{\eqref{Eq:elementary_integral}}{=}\; \frac{m+1}{2m} \abs{r_1 - r_2} , 
	\end{align*}
	where the two applications of \eqref{Eq:elementary_integral} use $q := 1 > 0$ and $q := -(m+1) < -1$, respectively, and the application of \eqref{Eq:Lipschitz_property} uses $v := u_1^{-1/(m+1)} \geq 1$. By definition of the Dobrushin coefficient, the estimation yields the claimed bound.
\end{proof}

In the following we provide a spectral gap identity of ISS, similar to those in \cite{SlavaUSS,PSS_gap,k-PSS,PhilipDiss}, which states that the spectral gap of ISS for a target density $\varrho$ on $(G,\B(G),\xi)$ depends only on its corresponding \textit{level-set function}
\begin{equation*}
	\ell_{\varrho,\xi} \colon \ooint{0}{\infty} \ra \coint{0}{\infty}, \quad
	t \mapsto \xi(L(\varrho, t)) .
\end{equation*}
For PSS, i.e., for $\xi = \zeta$, this is $\ell_{\varrho,\zeta}(t) = \zeta(L(\varrho,t))$.
The proof of the corresponding statement is available in \cite[Theorem~3.5]{PSS_gap}. 
\begin{proposition} \label{Prop:gap_identity}
	For $i=1,2$, let $(G_i,\B(G_i),\xi_i)$ be $\sigma$-finite measure spaces with $G_i \subseteq \R^d$ and $\xi_i$ being absolutely continuous w.r.t.~$\lambda_d$. Additionally, let $\nu_i$ be a distribution on $(G_i,\B(G_i))$ that admits an (unnormalized) density $\varrho_i$ relative to $\xi_i$. Denote by $\I_i$ the transition kernel of ISS on $(G_i,\B(G_i),\xi_i)$ for target density $\varrho_i$. If the level set functions corresponding to $\I_1$ and $\I_2$ coincide, meaning $\ell_{\varrho_1,\xi_1\!}(t) = \ell_{\varrho_2,\xi_2\!}(t)$ for all $\ooint{0}{\infty}$,
	then
	\begin{equation*}
		\gap_{\nu_1\!}(\I_1)
		= \gap_{\nu_2\!}(\I_2) .
	\end{equation*}
\end{proposition}

We formulate an elementary result on the interplay between strict monotonicity, convexity and function inversion, see \cite[Lemma A.4]{PSS_gap} for a proof.

\begin{lemma} \label{Lem:inverse_convexity}
	Let $D_h, I_h \subseteq \R$ be (possibly unbounded) intervals and let $h \colon D_h \ra I_h$ be a continuous, strictly monotone function that maps surjectively onto $I_h$. Then $h$ is bijective and its inverse ${h^{-1} \colon I_h \ra D_h}$ has the same monotonicity property as $h$. Moreover, 
	\begin{itemize}
		\item if $h$ is strictly increasing, it is convex if and only if $h^{-1}$ is concave; and
		\item if $h$ is strictly decreasing, it is convex if and only if $h^{-1}$ is convex.
	\end{itemize}
\end{lemma}

With all the aforementioned tools and results we are now able to provide the proof of Theorem~\ref{Thm:PSS_gap_ht}. The overall strategy is to leverage Proposition \ref{Prop:gap_identity} to identify the spectral gap from the theorem's claim with that of PSS for the auxiliary target density on $\coint{0}{\infty}$ given by the inverse level set function $\ell_{\varrho,\zeta}^{-1}$ with $\varrho := Z(p)$. Additionally, by tracing this auxiliary setup back to Lemma~\ref{Lem:PSS_contraction_ht}, we show it to be Wasserstein contractive, which by Proposition~\ref{Prop:contraction_to_gap} entails a bound on its spectral gap. Altogether, this yields the claimed bound for the original target $p$.

\begin{proof}[Proof of Theorem \ref{Thm:PSS_gap_ht}]
	We proceed in three steps: \\
	\noindent\emph{Step 1: Identifying the spectral gaps.} We show that the spectral gap of PSS for $\varrho$ coincides with that of PSS for an auxiliary density $\eta$ on $\coint{0}{\infty}$. For this we verify \eqref{ProofEnum:ell_via_rmin_rmax} and \eqref{ProofEnum:ells_coincide} below.
	\begin{longlist}
		\item\label{ProofEnum:ell_via_rmin_rmax} Using the functions $r_{\min} \colon \ooint{0}{\sup \varrho} \ra \coint{0}{\infty}$ and $r_{\max} \colon \ooint{0}{\sup \varrho} \ra \coint{0}{\infty}$ from Lemma \ref{Lem:simplified_slice}, for any $t \in \ooint{0}{\sup \varrho}$ the level set function satisfies
		\begin{equation*}
			\ell_{\varrho,\zeta}(t)
			= \sphsurf_{d-1} \cdot \big( r_{\max}(t) - r_{\min}(t) \big).
		\end{equation*}

		\vspace{1ex}
		\emph{Proof of \eqref{ProofEnum:ell_via_rmin_rmax}:} 
		By $\lambda_1(\mathsf{I}(t)) = r_{\max}(t) - r_{\min}(t)$, Corollary \ref{Cor:zeta_t_product} yields
		\begin{equation*}
			\ell_{\varrho,\zeta}(t)
			= \zeta(L(\varrho,t)) 
			= \sphsurf_{d-1} \cdot \big( r_{\max}(t) - r_{\min}(t) \big) . 
		\end{equation*}
		\item\label{ProofEnum:ells_coincide} Denote by $\ell_{\varrho,\zeta}^{-1} \colon \coint{0}{\infty} \ra \ocint{0}{\sup \varrho}$ the inverse of the restriction of $\ell_{\varrho,\zeta}$ to $\ocint{0}{\sup \varrho}$. Then, for any $ t \in \ooint{0}{\infty}$ the auxiliary density $\eta := \ell_{\varrho,\zeta}^{-1}$ satisfies $\ell_{\eta,\lambda_1\!}(t) = \ell_{\varrho,\zeta}(t)$.

		\vspace{1ex}
		\emph{Proof of \eqref{ProofEnum:ells_coincide}:} By the analysis in the proof of Lemma \ref{Lem:simplified_slice} and the fact that the inversion of a strictly monotone function preserves its monotonicity property, $r_{\max}$ is strictly decreasing and $r_{\min}$ strictly increasing. Thus the representation from \eqref{ProofEnum:ell_via_rmin_rmax} shows the restriction of $\ell_{\varrho,\zeta}$ to $\ocint{0}{\sup \varrho}$ to be strictly decreasing, which ensures the well-definedness of this restriction's inverse $\ell_{\varrho,\zeta}^{-1}$. Furthermore, for $t \in \ocint{0}{\sup \varrho}$ we have
		\begin{align*}
			\ell_{\eta,\lambda_1\!}(t)
			= \lambda_1(L(\eta,t)) 
			&= \lambda_1(\{r \in \coint{0}{\infty} \colon \ell_{\varrho,\zeta}^{-1}(r) > t \}) \\ 
			&= \lambda_1(\{r \in \coint{0}{\infty} \colon r < \ell_{\varrho,\zeta}(t) \}) 
			= \lambda_1(\coint{0}{\ell_{\varrho,\zeta}(t)})
			= \ell_{\varrho,\zeta}(t) ,
		\end{align*}
		where the third equality relies on $\ell_{\varrho,\zeta}$ being strictly decreasing. For $t > \sup \varrho$ both sides vanish, since $L(\eta,t) = L(\varrho,t) = \emptyset$.
	\end{longlist}
	\noindent\emph{Step 2: Establishing contraction of the auxiliary setup.} We now show that PSS for the auxiliary density $\eta$ from \eqref{ProofEnum:ells_coincide} is Wasserstein contractive. For this we verify \eqref{Eq:h_3_convex}--\eqref{ProofEnum:contraction} below.
	\begin{longlist}\setcounter{longlist}{2}
		\item\label{Eq:h_3_convex} With $h_1 \colon \coint{0}{\infty} \ra \coint{0}{\infty}$ defined as in \eqref{Eq:aux_fct_h_1}, the auxiliary function
		\begin{equation*}
			h_3 \colon \coint{0}{\infty} \ra \coint{0}{\infty} , \quad
			r \mapsto h_1(r)^{-1/(m+1)}
		\end{equation*}
		is convex.

		\vspace{1ex}
		\emph{Proof of \eqref{Eq:h_3_convex}:} For notational convenience, we set $a := (d-1)/(m+1)$, which allows us to write
		\begin{equation*}
			h_3(r)
			= h_1(r)^{-1/(m+1)}
			= \big( r^{d-1} \psi(r)^{-(d+m)} \big)^{-1/(m+1)}
			= r^{-a} \psi(r)^{a+1} .
		\end{equation*}
		Standard differentiation rules yield 
		\begin{equation*}
			h_3^{\prime}(r)
			= \big((a+1) r \psi^{\prime}(r) - a \, \psi(r)\big) r^{-(a+1)} \psi(r)^a 
		\end{equation*}
		as well as
		\begin{equation*}
			h_3^{\prime\prime}(r)
			= \Big( \underbrace{a(a+1) \big(r \psi^{\prime}(r) - \psi(r)\big)^2}_{\geq 0} + \underbrace{(a+1) r^2 \psi(r) \psi^{\prime\prime}(r)}_{\geq 0} \Big) \underbrace{r^{-(a+2)} \psi(r)^{a-1}}_{> 0} 
			\geq 0 ,
		\end{equation*}
		where the latter is known to imply that $h_3$ is convex.
		\item\label{ProofEnum:varphi} The auxiliary function
		\begin{equation*}
			\varphi \colon \coint{0}{\infty} \ra \R , \quad
			r \mapsto \ell_{\varrho,\zeta}^{-1}(r)^{-1/(m+1)}
		\end{equation*}
		is continuously differentiable, strictly increasing and convex.

		\vspace{1ex}
		\emph{Proof of \eqref{ProofEnum:varphi}:} By the chain rule and several applications of the inverse function theorem, the continuous differentiability of $\varphi$ follows from that of $h_1$. As explained in the proof of \eqref{ProofEnum:ells_coincide}, the restriction of $\ell_{\varrho,\zeta}$ to $\ocint{0}{\sup \varrho}$ is strictly decreasing, and so its inverse $\ell_{\varrho,\zeta}^{-1}$ is strictly decreasing as well. Hence, $\varphi$ is the composition of two strictly decreasing functions, $\ell_{\varrho,\zeta}^{-1}$ and $r \mapsto r^{-1/(m+1)}$, and therefore strictly increasing.

		For the convexity of $\varphi$, note that by \eqref{Eq:h_3_convex} the restrictions $h_4 := h_3|_{\ocint{0}{\rmode}}$ and $h_5 := h_3|_{\coint{\rmode}{\infty}}$, given as
		\begin{equation*}
			h_4
			\colon \ocint{0}{\rmode} \ra \coint{h_1(\rmode)^{-1/(m+1)}}{\infty}, \quad
			r \mapsto h_1(r)^{-1/(m+1)}
		\end{equation*}
		and
		\begin{equation*}
			h_5
			\colon \coint{\rmode}{\infty} \ra \coint{h_1(\rmode)^{-1/(m+1)}}{\infty}, \quad
			r \mapsto h_1(r)^{-1/(m+1)} ,
		\end{equation*}
		are both convex functions. The function $h_4$ is the composition of the strictly increasing function $h_1|_{\ocint{0}{\rmode}}$ and the strictly decreasing function $s \mapsto s^{-1/(m+1)}$, so it is strictly decreasing. Analogously, $h_5$ is the composition of the strictly decreasing functions $h_1|_{\coint{\rmode}{\infty}}$ and $s \mapsto s^{-1/(m+1)}$, and therefore strictly increasing. Hence, by Lemma \ref{Lem:inverse_convexity}, the inverse
		\begin{equation*}
			h_4^{-1} \colon \coint{h_1(\rmode)^{-1/(m+1)}}{\infty} \ra \ocint{0}{\rmode}, \quad
			s \mapsto r_{\min}(s^{-(m+1)})
		\end{equation*}
		is again convex, whereas the inverse
		\begin{equation*}
			h_5^{-1} \colon \coint{h_1(\rmode)^{-1/(m+1)}}{\infty} \ra \coint{\rmode}{\infty}, \quad
			s \mapsto r_{\max}(s^{-(m+1)})
		\end{equation*}
		is concave. The inverse of $\varphi$ is given by
		\begin{equation*}
			\varphi^{-1} \colon \coint{h_1(\rmode)^{-1/(m+1)}}{\infty} \ra \coint{0}{\infty} , \quad
			s \mapsto \ell_{\varrho,\zeta}(s^{-(m+1)}) ,
		\end{equation*}
		which, by \eqref{ProofEnum:ell_via_rmin_rmax}, we may rewrite as
		\begin{equation*}
			\varphi^{-1}(s)
			= \sphsurf_{d-1} \, \Big( r_{\max}\big(s^{-(m+1)}\big) - r_{\min}\big(s^{-(m+1)}\big) \! \Big)
			= \sphsurf_{d-1} \, \big( h_5^{-1}(s) - h_4^{-1}(s) \big) ,
		\end{equation*}
		so that the concavity of $h_5^{-1}$, the convexity of $h_4^{-1}$ and the fact that $\sphsurf_{d-1} > 0$ altogether show that $\varphi^{-1}$ is concave. Because $\varphi^{-1}$ is strictly increasing as well, one last application of Lemma~\ref{Lem:inverse_convexity} thus yields the convexity of $\varphi$.
		\item\label{ProofEnum:contraction} The transition kernel $J$ of PSS for $\eta$ satisfies
		\begin{equation*}
			\Dob(J)
			\leq \frac{m+1}{2m} .
		\end{equation*}

		\vspace{1ex}
		\emph{Proof of \eqref{ProofEnum:contraction}:} With the auxiliary function $\varphi$ from \eqref{ProofEnum:varphi}, we may write
		\begin{equation*}
			\eta(r)
			= \ell_{\varrho,\zeta}^{-1}(r)
			= \varphi(r)^{-(m+1)} ,
			\qquad r \in \coint{0}{\infty} .
		\end{equation*}
		By \eqref{ProofEnum:varphi}, Lemma~\ref{Lem:PSS_contraction_ht} applies with $\psi = \varphi$ and yields \eqref{ProofEnum:contraction}.
	\end{longlist}

	\noindent\emph{Step 3: Conclusion.} Using Steps~1 and~2 we conclude the proof of the theorem. Denote by $\pi$ the distribution on $(\coint{0}{\infty}, \B(\coint{0}{\infty}))$ with density $\eta$. Then
	\begin{equation*}
		\gap_{\nu}(\I)
		= \gap_{\pi}(J) 
		\geq 1 - \Dob(J) 
		\geq \frac{m-1}{2m} , 
	\end{equation*}
	where the first equality follows from \eqref{ProofEnum:ells_coincide} by Proposition~\ref{Prop:gap_identity}, the first inequality is an application of Proposition~\ref{Prop:contraction_to_gap}, and the second inequality holds by \eqref{ProofEnum:contraction}. Here we used that on $\coint{0}{\infty}$ the reference measure of PSS is $\lambda_1$.
\end{proof}

\section{Experimental Details} \label{App:exp_details}

\subsection{BCLR Target} \label{SubApp:BCLR_target}

The \textit{CoverType} data set of \cite{CoverTypeURL} records cartographic features of $N = 581\,012$ square patches of land in the Roosevelt National Forest (located in Colorado, USA) and an (independently determined) classification of each area into one of $7$ different cover types. There are $10$ integer-valued numerical features as well as two categorical features, the latter of which are one-hot encoded into $4$ and $40$ binary columns, respectively. Accordingly, the raw data set contains feature vectors of dimension $d_{\nft{raw}} = 54$.

We preprocess these feature vectors as follows: To remove the inherent redundancy of the one-hot encodings, we discard one binary column from each categorical feature. We then shift and scale the $10$ numerical features to arithmetic mean zero and empirical standard deviation\footnote{Following \citet{Gelman_weakly_informative}, we scale to standard deviation $0.5$ rather than $1$, the former being the standard deviation of a binary feature that takes both values equally often.} $0.5$, while leaving the remaining binary columns intact. Finally, to provide the decision hyperplane of the logistic regression model with an intercept, we pad the feature vectors with a constant feature, bringing them to their final size $d = 53$.

Since the standard logistic regression model requires binary labels, we assign the label $+1$ to all data points of cover type $2$ and the label $-1$ to all others. Intuitively, this turns the task of predicting the exact cover type of a data point into that of predicting whether or not it is of type $2$. With $n_+ = 283\,301$ data points labeled $+1$ and $n_- = 297\,711$ labeled $-1$, the resulting data set is reasonably balanced.

Denote the preprocessed data set as $(f^{(n)}, \ell^{(n)})_{1\leq n\leq N} \subset \R^d \times \{-1, 1\}$. Since the logistic regression likelihood depends on each data point only through the product of features and label, the coreset construction of \cite{BCLR} works with the combined vectors $a^{(n)} := \ell^{(n)} f^{(n)} \in \R^d$. It constructs a weighted subset of the data set, the coreset $(\beta_i, c^{(i)})_{1 \leq i \leq M}$ for some for $M$ significantly smaller than $N$.
Here, the $\beta_i > 0$ act as weights and the $c^{(i)}$ satisfy
\begin{equation*}
	\{c^{(i)} \colon 1 \leq i \leq M\}
	\subset \{a^{(n)} \colon 1 \leq n \leq N \} .
\end{equation*}
Under the ordinary logistic regression model, the data set's log likelihood is given by
\begin{equation*}
	\Lambda(x)
	:= -\sum_{n=1}^N \log\!\big(1 + \exp\!\big(\! -\langle a^{(n)}, x \rangle\big)\big)
\end{equation*}
and each evaluation of $\Lambda$ carries a computational cost proportional to $N d$.
In the coreset approach, the exact log likelihood $\Lambda$ is replaced by
\begin{equation*}
	\widehat{\Lambda}(x)
	:= - \sum_{i=1}^M \beta_i \log\!\big(1 + \exp\!\big(\! -\langle c^{(i)}, x\rangle\big)\big) ,
\end{equation*}
whose evaluation cost is only proportional to $M d$. By \cite[Theorem 3.2]{BCLR}, $\widehat{\Lambda}$ approximates $\Lambda$ with high probability up to a small relative error, uniformly on a ball around the origin whose radius $R$ is a parameter of the algorithm. To obtain a target distribution from such a coreset, we treat $\widehat{\Lambda}$ as the log likelihood and additionally impose the Gaussian prior $\nor_d(\fatzero, d^{-1} I_d)$. An unnormalized log density of the resulting distribution is then given by \eqref{Eq:BCLR_target}.

To compute a Bayesian coreset of our preprocessed CoverType data, we apply the algorithm of \cite{BCLR} with a maximum coreset size of $M_{\max} = 2500$. As suggested in their experiments section, we use $k = 6$ clusters and set the radius parameter to $R = 3 / \sqrt{s_k}$, with $s_k$ denoting the normalized $k$-means score of the clustered data. Note that the coreset algorithm is itself randomized, so that the coreset it generates can vary even if the data and parameters are kept fixed. However, in our re-runs of the experiment, we have found the impact of this effect on the difficulty of the sampling task to be negligible.

Another noteworthy aspect of our BCLR target is that even after removing the redundant columns, the one-hot encoding still induces many strong correlations between the coordinates of the target (cf.~Figure \ref{Fig:BCLR_corr_mats}). Consequently, any MCMC method that does not adapt to the target's covariance structure usually performs poorly. Hence, in our experiment we only run methods that perform such adaptations.

\subsection{Heavy-Tailed BLR Targets} \label{SubApp:ht_BLR_targets}

To generate a binary classification data set whose classes are well separated in space, we draw the raw feature vectors of each class from the uniform distribution on a separate Euclidean ball in $\R^{d-1}$. For the data points with label $+1$, we center the ball at $c_+ := (d-1)^{-1/2} (1,\dots,1)^{\top} \in \R^{d-1}$, and for those with label $-1$ at ${c_- := -c_+}$. The radius of each ball is set to $r_{\pm} := 1 - b$ with buffer radius $b = 0.5$. As the centers satisfy $\norm{c_+ - c_-} = 2$, these choices guarantee that no two points from different classes can have a Euclidean distance of less than $2 b = 1$. In other words, the Euclidean balls containing the two classes are separated by an empty region whose width equals the sum of the balls' radii. Since a perfectly balanced data set would not be realistic, we set the class sizes to $n_+ := 600$ and $n_- := 400$, bringing the overall size to $N := n_+ + n_- = 1000$ data points.

After generating the raw data set, we shift and scale each of the $d-1$ features to arithmetic mean zero and empirical variance one, and then pad the feature vectors with a constant feature to provide the decision hyperplane with an intercept.

To generate the barely linearly separable data set, we start by drawing raw feature vectors from the $(d-1)$-dimensional standard Gaussian, normalizing and padding them as described above. We then assign labels to the preprocessed feature vectors by classifying them with a ground truth parameter $x_{\nft{gt}} \in \R^d$. The entries of this $x_{\nft{gt}}$ are chosen as independent draws from $\U_{\ccint{0.75}{1.25}}$. As mentioned before, the dimension is set to $d := 25$ for both experiments.

\subsection{Samplers and Settings} \label{SubApp:samplers_settings}

Stereographic slice sampling (SSS) is closely related to GPSS. We briefly outline SSS and its relation to GPSS. Employing the stereographic MCMC framework proposed by \cite{StereoMCMC}, SSS starts by transforming a given target distribution $\nu$ on $\R^d$ into an auxiliary distribution $\tilde{\nu}$ on $\sph^d$ by means of a generalized inverse stereographic projection. It then applies geodesic slice sampling on the sphere (as proposed by \cite{GSSS}) to $\tilde{\nu}$, producing $\sph^d$-valued approximate samples. Finally, these samples are projected back to $\R^d$ using the analytical inverse of the transformation initially applied to $\nu$. Depending on whether the parameters of the projections are kept fixed or adaptively learned during sampling, SSS is either a proper MCMC method that leaves $\nu$ stationary or an adaptive one. At their core, SSS and GPSS rely on the same building block, geodesic slice sampling on a sphere, and mainly differ in how they transfer the target to the sphere, namely by stereographic projection and by polar coordinates, respectively. For further details on SSS, as well as on HRUSS and NUTS, we refer to \cite{AdaSSS,MacKay,NUTS}.

In each of our experiments, all samplers are granted the same number $\nchains$ of parallel chains and $\nits$ of iterations per chain. The former is always set to $\nchains = 10$. For the latter, we use $\nits = 10^5$, except in the experiments on BCLR and dimension-independence for light-tailed targets, where we reduce it to $\nits = 5 \cdot 10^4$.

For each target distribution, we generate a common set of $\nchains$ initial states by independent draws from some initial distribution $\pi$. We then initialize each sampler's parallel chains with these states. Specifically, we use $\pi := \nor_d(\fatzero, d^{-1} I_d)$ in both the experiment on dimension-independence for the light-tailed target \eqref{Eq:dim_indep_experiment_lt} and the one on BCLR with CoverType data. In the experiment on dimension-independence for the heavy-tailed target \eqref{Eq:dim_indep_experiment_ht}, we initialize the samplers with independent draws from the target distribution itself to eliminate the need for a burn-in period. Finally, in both of the experiments on heavy-tailed BLR, we first compute a maximum likelihood estimator $x_{\nft{MLE}} \in \R^d$ for the logistic regression model, using the solver provided by the Python library \texttt{scikit-learn}. We then use $\pi := \nor_d(x_{\nft{MLE}}, 10^{-2} I_d)$ as the initial distribution.

For the three PATT samplers, the iteration budget $\nits$ is split into an initialization burn-in phase (IBP) and an affine transformation tuning (ATT) phase according to $\nibp := 0.1 \nits$ and $\natt := 0.9 \nits$. Note that we use the same split for all PATT samplers in all experiments featuring them. For Stan's NUTS, the budget is split into a warm-up phase (used for adapting step sizes and preconditioning with the target's covariance) and a homogeneous phase according to $\nwarmup := 0.25 \nits$ and $\nhom := 0.75 \nits$, with these ratios again being kept the same across the experiments.

For GPSS and HRUSS, as well as their PATT versions, we need to specify the hyperparameter $\mathsf{w} > 0$, and the PATT samplers require separate choices for the IBP and ATT phase. However, the samplers' performances are not sensitive to the value of this hyperparameter, unless it is chosen far too small.
We therefore set $\wibp := 5$ and $\watt := 2.5$ in both the experiment on BCLR and that on heavy-tailed BLR with barely separated data. In the experiment on heavy-tailed BLR with well-separated data, we use $\wibp := 5 d = 125$ and $\watt := 5$ for PATT-GPSS, as well as $\wibp := 5$ and $\watt := 2.5$ for PATT-HRUSS. In the experiments on dimension-independence, we choose these parameters more carefully to keep the TDE/it under control across vastly different dimensions, which we accomplish through some preliminary runs. For the light-tailed target \eqref{Eq:dim_indep_experiment_lt}, we run GPSS with $\mathsf{w} := 0.5 + 4 / \log_2(d)$ and HRUSS with $\mathsf{w} := 1 + 4 / \log_2(d)$. For the heavy-tailed target \eqref{Eq:dim_indep_experiment_ht}, we use $\mathsf{w} := 0.5 d + 30$ for GPSS and $\mathsf{w} := 5$ for HRUSS. All PATT samplers rely on the adjustment types \texttt{mean} and \texttt{cov}, i.e.~they base the affine transformations on the empirical means and covariances of their samples.

As mentioned earlier, we run the \textit{Stan} implementation of NUTS, calling it from Python via the \texttt{cmdstanpy} package\footnote{\href{https://mc-stan.org/cmdstanpy/}{https://mc-stan.org/cmdstanpy/}} in version 1.3.0. More specifically, we use the \texttt{sample} function of its \texttt{CmdStanModel} class with the parameters described above, as well as one thread per chain, the same initial states as for the other samplers, and the \texttt{dense} setting of the mass matrix parameter.

Of the four samplers used in the logistic regression experiments, only NUTS stops adapting, namely at the end of its warm-up phase, after which it is a `proper', non-adaptive MCMC method. In contrast, the PATT samplers not only keep adapting at prescribed iterations throughout their runs, but also let their different chains interact (whereas NUTS' chains are completely independent). However, further diagnostics of the experiments (contained in the published code but not shown here) suggest that the affine transformations of the PATT samplers change only marginally after the first half of each run. In the second half, on which our performance metrics are based (see Appendix~\ref{SubApp:performance_metrics}), the PATT samplers therefore essentially behave like independent non-adaptive chains.

\subsection{Performance Metrics} \label{SubApp:performance_metrics}

Since we care more about the samplers' long-term performance than about how well they do in the early stages of sampling, we typically grant the samplers a generous burn-in period and only compute the performance metrics from the samples generated afterwards. Specifically, the lengths of these burn-in periods are chosen as follows. In the experiment on the dimension-independence of GPSS for light-tailed targets, we discard the first $\nburn = 10^4$ of the total number of $\nits = 5 \cdot 10^4$ iterations. In the analogous experiment for heavy-tailed targets, we only discard the initial states, because the samplers are initialized at stationarity, using exact draws from the target distribution. When computing the performance metrics in the different logistic regression experiments, see Tables \ref{Tab:BCLR}, \ref{Tab:ht_BLR_v1} and \ref{Tab:ht_BLR_v2}, we always discard the first half of iterations in each experiment as a burn-in period.

Regarding the performance metrics themselves, the number of target density evaluations and amount of wall-clock time required for each iteration of each chain are directly counted and measured within the samplers themselves. The only exception to this are the per-iteration runtimes of NUTS, which are generally not provided by Stan and therefore have to be estimated from the sampler's overall runtime (including its burn-in period). While these granular measurements would allow for a much more detailed analysis of how the computational effort is distributed over different iterations (see e.g.~the corresponding plots in the experiments' Jupyter notebooks), here we only compute some summary statistics from them. To determine the \textit{target density evaluations per iteration} (TDE/it), we simply take the arithmetic mean over all per-iteration, per-chain TDE counts within the analysis window (i.e.~after the burn-in period)\footnote{Notably, TDE/it measures the computational effort per iteration \textit{per chain}, not across all the parallel chains.}. For the \textit{samples per second of runtime} (Samples/s) in the logistic regression experiments, we take the parallelization of the samplers into account by determining the wall-clock runtime of sampling within the analysis window as the maximum of the runtimes of the individual chains\footnote{Note that taking the maximum here only makes sense because the samplers analyzed this way are PATT samplers, which have mutually dependent chains and whose efficiency is ultimately limited by the slowest chain in each ensemble. For an independent ensemble of chains, we would take the arithmetic mean of the total runtimes per chain instead.} and dividing the overall number of samples generated in the analysis window (across all chains) by this wall-clock runtime.

To estimate the sequential dependence of the samples, we rely on the \textit{integrated autocorrelation time} (IAT), cf.~\cite[Section 11.5]{GelmanBDA}. In the experiments on dimension-independence, we mainly rely on ordinary IATs, which are based on a scalar-valued test function $g \colon \R^d \ra \R$. For HRUSS in the light-tailed setting \eqref{Eq:dim_indep_experiment_lt}, we use $g(x) := \norm{x}$. Similarly, in the heavy-tailed setting \eqref{Eq:dim_indep_experiment_ht}, we use $g(x) := \log(\norm{x})$ for both samplers. The latter is also used in the experiment on heavy-tailed BLR for well-separated data. However, for GPSS in the light-tailed setting \eqref{Eq:dim_indep_experiment_lt}, and also throughout the experiments on BCLR and heavy-tailed BLR with barely separable data, we rely on the \textit{mean IAT} instead. That is, we compute the IAT for each univariate marginal of the samples within each chain and then take the arithmetic mean of these IATs across the target's $d$ univariate marginals and the sampler's $\nchains$ parallel chains.  To compute the individual IAT values (for both ordinary and mean IATs), we rely on empirical autocorrelations and a stopping heuristic also described in Section 11.5 of \cite{GelmanBDA}.

For the two performance metrics involving \textit{effective samples} (ES), we rely on the mathematically well-justified convention (again see \citealp[Section~11.5]{GelmanBDA}) that the number of ES generated by a sampler is the nominal amount of samples it generates, divided by its IAT. With this convention, the number of \textit{target density evaluations per effective sample} (TDE/ES) is simply the product of TDE/it and mean IAT. Analogously, the number of \textit{effective samples generated per second of wall-clock runtime} (ES/s) is easily seen to be the quotient of Samples/s and mean IAT.

\section{Supplementary Plots}

\subsection{Bayesian Coreset Logistic Regression} \label{SubApp:BCLR_plots}
\phantom{}

\begin{figure}[h]
	\includegraphics[width=\textwidth]{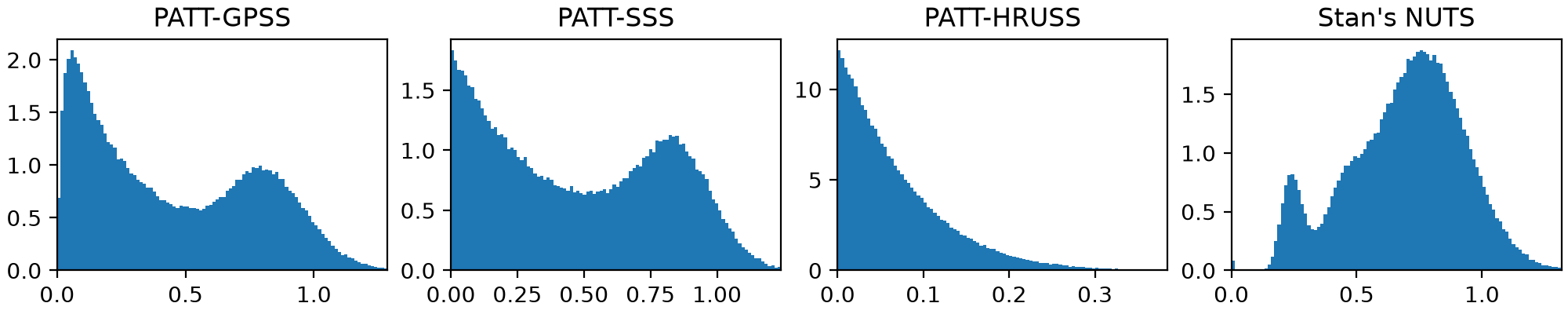}
	\vspace{-0.5cm}
	\caption{Histograms of the empirical step sizes of all samplers in the numerical experiment on BCLR for CoverType data, where the log target density takes the form \eqref{Eq:BCLR_target}. The step sizes displayed here are the Euclidean distances between any two consecutive samples generated by the same chain.}
	\label{Fig:BCLR_step_hists}
\end{figure}

\begin{figure}[h]
	\includegraphics[width=\textwidth]{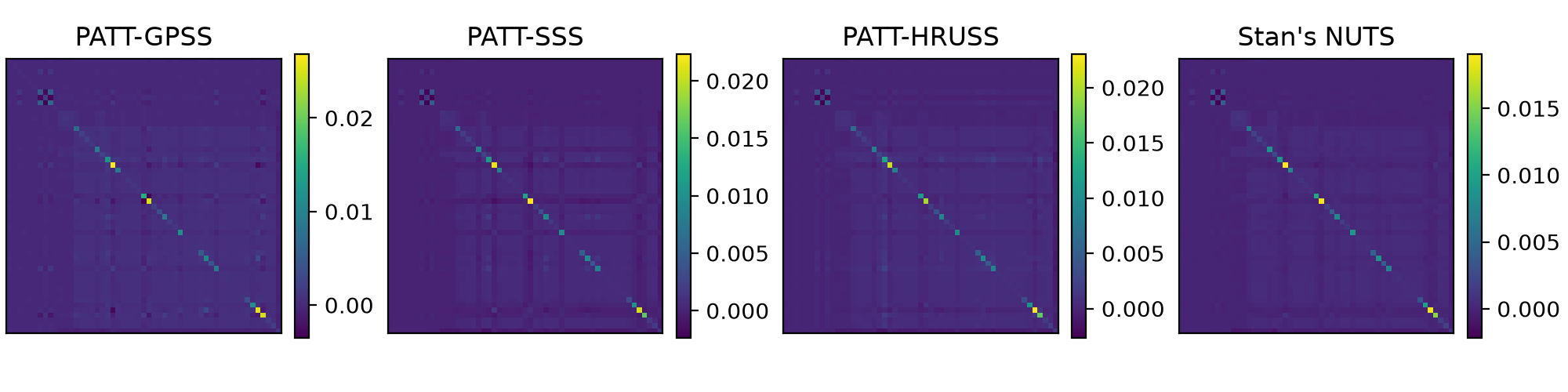}
	\vspace{-1cm}
	\caption{Final approximations of the target covariance matrix in the numerical experiment on BCLR for CoverType data, where the log target density takes the form \eqref{Eq:BCLR_target}. For each PATT sampler, the displayed matrix is the empirical covariance matrix computed in the final update of its affine transformation. For NUTS, it is the covariance approximation determined at the end of its warm-up phase.}
	\label{Fig:BCLR_cov_mats}
\end{figure}

\begin{figure}[h]
	\includegraphics[width=\textwidth]{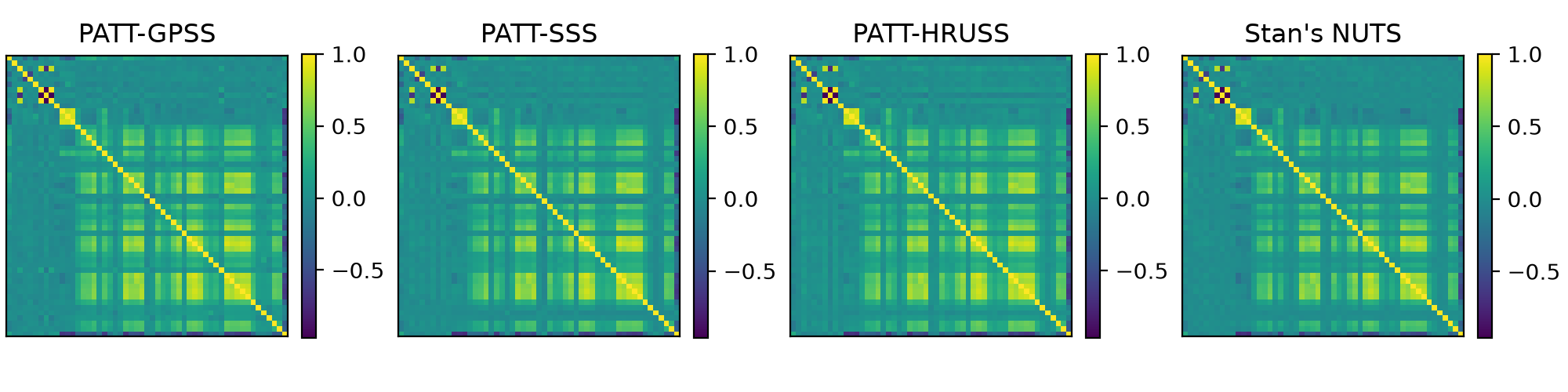}
	\vspace{-1cm}
	\caption{Approximations of the target correlation matrix in the numerical experiment on BCLR for CoverType data, where the log target density takes the form \eqref{Eq:BCLR_target}. The displayed matrices are directly computed from those of Figure \ref{Fig:BCLR_cov_mats} by rescaling all parameters to unit variance.}
	\label{Fig:BCLR_corr_mats}
\end{figure}

\newpage
\subsection{Heavy-Tailed Bayesian Logistic Regression} \label{SubApp:ht_BLR_plots}
\phantom{}

\begin{figure}[h]
	\includegraphics[width=\textwidth]{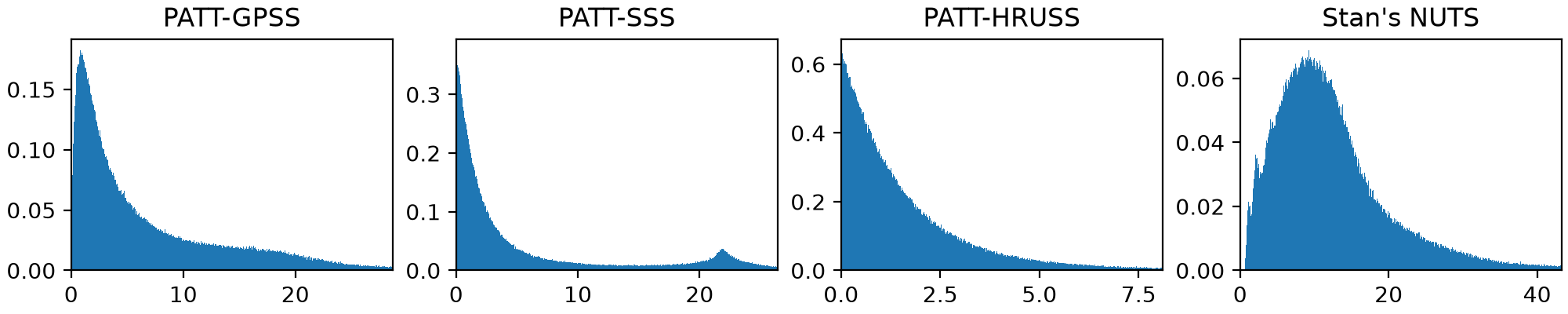}
	\vspace{-0.75cm}
	\caption{Histograms of the empirical step sizes (cf.~Figure \ref{Fig:BCLR_step_hists}) of all samplers in the numerical experiment on heavy-tailed BLR for comfortably separable data, where the log target density takes the form \eqref{Eq:ht_BLR_target}.}
	\label{Fig:ht_BLR_v1_step_hists}
\end{figure}

\begin{figure}[h]
	\includegraphics[width=\textwidth]{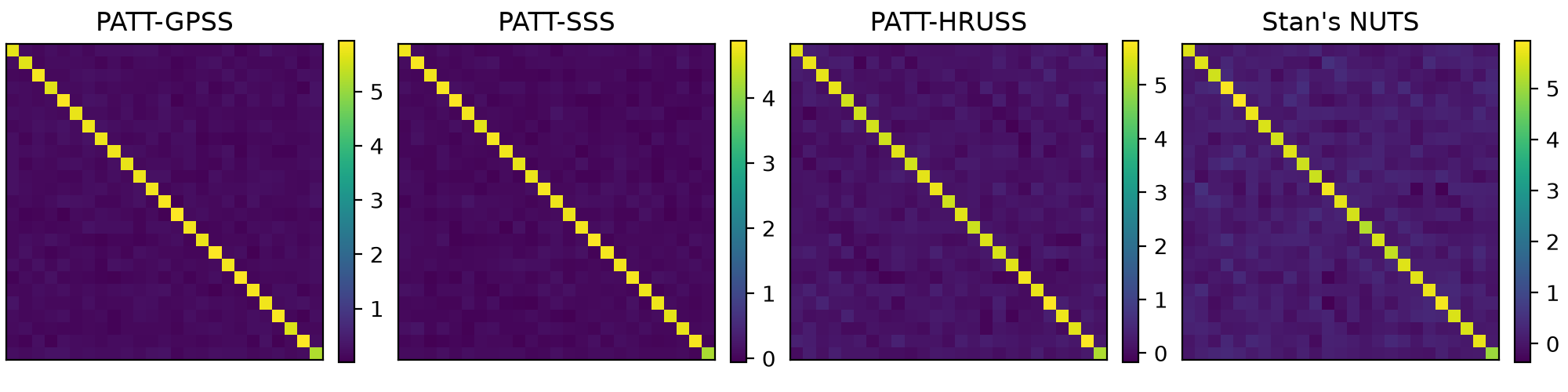}
	\vspace{-0.75cm}
	\caption{Final approximations of the target covariance matrix (cf.~Figure \ref{Fig:BCLR_cov_mats}) in the numerical experiment on heavy-tailed BLR for comfortably separable data, where the log target density takes the form \eqref{Eq:ht_BLR_target}.}
	\label{Fig:ht_BLR_v1_cov_mats}
\end{figure}

\begin{figure}[h]
	\includegraphics[width=\textwidth]{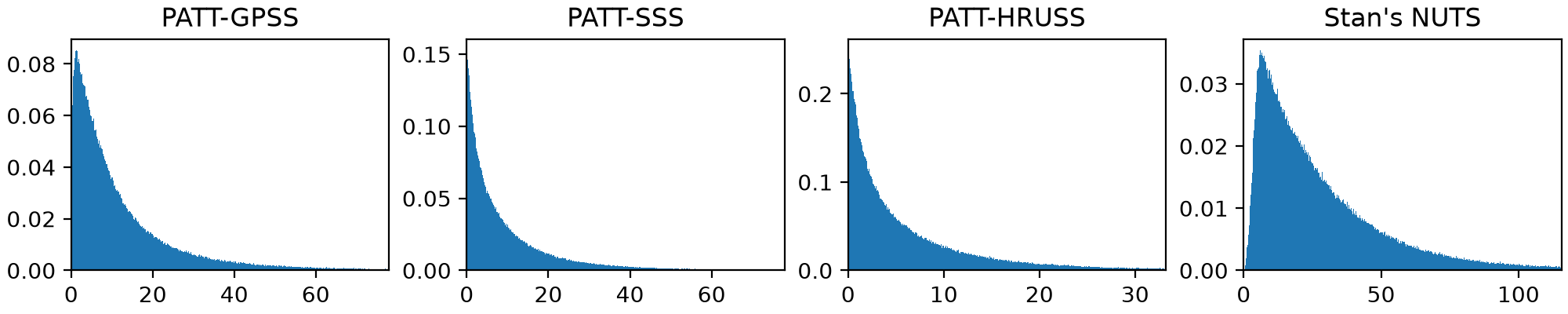}
	\vspace{-0.75cm}
	\caption{Histograms of the empirical step sizes (cf.~Figure \ref{Fig:BCLR_step_hists}) of all samplers in the numerical experiment on heavy-tailed BLR for barely separable data, where the log target density takes the form \eqref{Eq:ht_BLR_target}.}
	\label{Fig:ht_BLR_v2_step_hists}
\end{figure}

\begin{figure}[h]
	\includegraphics[width=\textwidth]{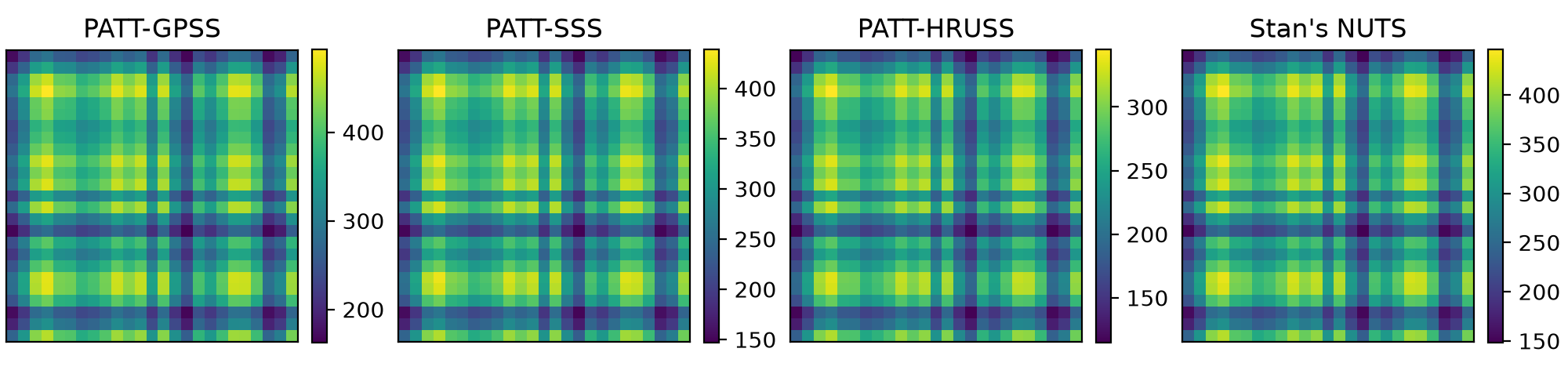}
	\vspace{-1cm}
	\caption{Final approximations of the target covariance matrix (cf.~Figure \ref{Fig:BCLR_cov_mats}) in the numerical experiment on heavy-tailed BLR for barely separable data, where the log target density takes the form \eqref{Eq:ht_BLR_target}.}
	\label{Fig:ht_BLR_v2_cov_mats}
\end{figure}

\begin{figure}[h]
	\includegraphics[width=\textwidth]{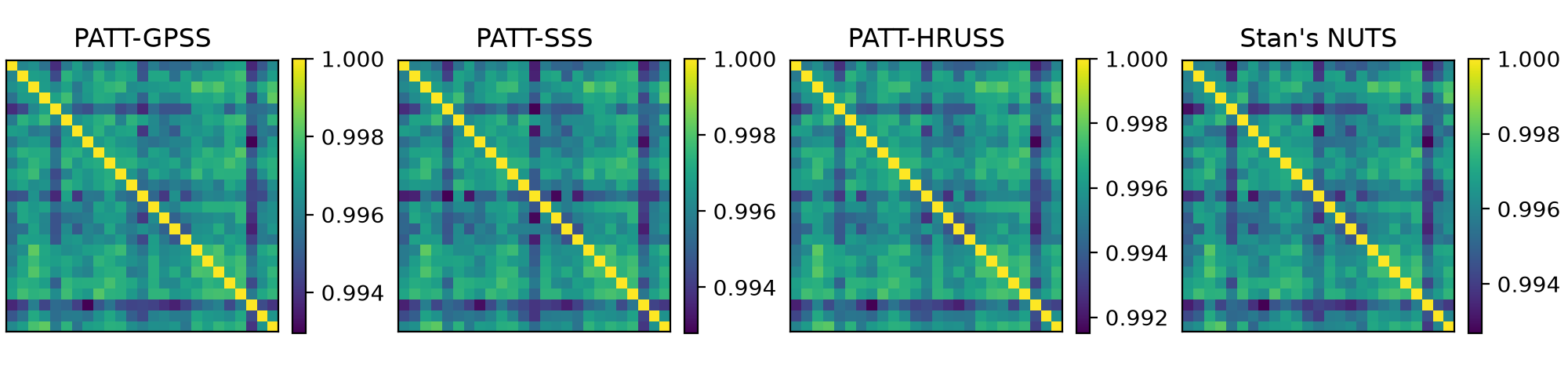}
	\vspace{-1cm}
	\caption{Approximations of the target correlation matrix (cf.~Figure \ref{Fig:BCLR_corr_mats}) in the numerical experiment on heavy-tailed BLR for barely separable data, where the log target density takes the form \eqref{Eq:ht_BLR_target}.}
	\label{Fig:ht_BLR_v2_corr_mats}
\end{figure}

\end{appendix}

\begin{acks}[Acknowledgments]
	We thank Mareike Hasenpflug for valuable comments regarding the algorithmic formulation of GPSS. Furthermore, we are grateful for illuminating discussions about hybrid slice sampling with Sam Power, Bj\"orn Sprungk and Andi Q. Wang.
\end{acks}

\begin{acks}[Disclaimer]
	Parts of this work, in particular Theorems~\ref{Thm:GPSS_gap_lt}, \ref{Thm:GPSS_gap_ht} and \ref{Thm:PSS_gap_ht}, are also contained in the doctoral thesis of the second author \citep{PhilipDiss}.
\end{acks}

\begin{funding}
	Daniel Rudolf gratefully acknowledges support of the Deutsche Forschungsgemeinschaft (DFG) within project 578618598.
	The research of Philip Schär has been partially funded by the DFG -- Project-ID 318763901 -- SFB1294.
\end{funding}


\section*{Statement on AI use}

The authors used an AI assistant to improve the language and presentation of the manuscript. The authors reviewed all suggested changes and take full responsibility for the content.

\end{document}